\documentclass[11pt,a4paper,reqno]{amsart}
\usepackage[margin=30mm]{geometry}
\usepackage{amsmath,amssymb,mathtools}
\usepackage{microtype}
\usepackage{needspace}
\usepackage{xcolor}
\usepackage[hidelinks]{hyperref}
\makeatletter
\renewcommand{\l@subsection}{\@tocline{2}{0pt}{2pc}{5pc}{}}
\makeatother
\numberwithin{equation}{section}
\newtheorem{theorem}{Theorem}[section]
\newtheorem{proposition}[theorem]{Proposition}
\newtheorem{lemma}[theorem]{Lemma}
\newtheorem{corollary}[theorem]{Corollary}
\newtheoremstyle{italicremark}{}{}{\itshape\emergencystretch=2em}{}{\bfseries}{.}
  {5pt plus1pt minus1pt}{}
\theoremstyle{italicremark}
\newtheorem{remark}[theorem]{Remark}
\newcommand{\E}{\mathbb E}
\newcommand{\PP}{\mathbb P}
\newcommand{\R}{\mathbb R}
\newcommand{\Z}{\mathbb Z}
\newcommand{\1}{\mathbf 1}
\DeclareMathOperator{\Var}{Var}

\title[Full-path overlap in strong disorder]{Full-path overlap for directed polymers in strong disorder}
\author[Z. Li]{Zi'an Li}
\address{Research Center for Mathematics and Interdisciplinary Sciences,
Shandong University, Qingdao 266237, China}
\email{202117106@mail.sdu.edu.cn}
\author[R. Sun]{Rongfeng Sun}
\address{Department of Mathematics, National University of Singapore,
10 Lower Kent Ridge Road, 119076 Singapore}
\email{matsr@nus.edu.sg}
\author[R. Wei]{Ran Wei}
\address{Department of Financial and Actuarial Mathematics,
Xi'an Jiaotong-Liverpool University, 111 Ren'ai Road,
Suzhou 215123, China}
\email{ran.wei@xjtlu.edu.cn}
\author[H. Zhang]{Hang Zhang}
\address{Research Center for Mathematics and Interdisciplinary Sciences,
Shandong University, Qingdao 266237, China}
\email{202217118@mail.sdu.edu.cn}
\date{\today}

\begin{document}

\begin{abstract}
The directed polymer model is a disordered system in which a Gibbs change
of measure for a random walk favours paths that collect large values from an
i.i.d.\ space-time random environment. The model undergoes a transition 
from a weak disorder phase with diffusive paths to a strong disorder phase, where 
paths are expected to be superdiffusive, but two paths sampled independently in the 
same environment should collide at a positive fraction of times. Such
full-path overlap results have previously been proved by Chatterjee~\cite{Chatterjee19} for a
family of bounded disorder laws at low temperature, and by Bates and
Chatterjee~\cite{BatesChatterjee20} for Gaussian disorder under a condition on the free energy.
We extend these results to the entire strong disorder phase for disorder with finite
exponential moments near zero. We also prove full-path overlap whenever the 
annealed free energy is infinite.
\end{abstract}
\maketitle

{\small\tableofcontents}

\section{Introduction}

The directed polymer model defines a random walk interacting with a space-time random
environment (disorder), such that the law of the random walk is exponentially
tilted by a Gibbs weight in favour of paths that collect large values of disorder.
The model was introduced by Huse and Henley~\cite{HuseHenley85} to study
domain walls in Ising models with random couplings. Its rigorous
mathematical study began with Imbrie and Spencer~\cite{ImbrieSpencer88}.
The model is also closely connected to random interface growth and the
Kardar--Parisi--Zhang (KPZ) universality class, with its point-to-point log
partition functions playing the role of interface
height~\cite{KardarParisiZhang86}. The KPZ universality class is best understood in 
spatial dimension one due to the rich integrable structures~\cite{Corwin12}, while 
rigorous results in higher dimension remain very limited. 

The directed polymer model is one of the simplest disordered systems with a
phase transition as the inverse temperature (or disorder strength) varies. 
The competition between the walk's entropy and the energetic gain from the 
disorder produces a transition from a weak disorder phase, where paths are 
diffusive, to a strong disorder phase, where paths are expected to localize in
a narrow corridor that moves at superdiffusive speed away from the starting
point. In the latter regime, a central prediction 
is that two paths sampled independently in the same environment should 
coincide for a positive fraction of time. The goal of this paper is to extend
previous results on full-path localisation by Chatterjee~\cite{Chatterjee19}
and by Bates and Chatterjee~\cite{BatesChatterjee20} to more general disorder
in the full strong disorder phase (see Theorem \ref{thm:main} below). We refer to
\cite{Comets17} for a systematic account of the directed polymer model and to
\cite{Zygouras24, JunkLacoin26Bounded, JunkLacoin26, Lacoin26Smooth} for more
recent developments.

\subsection{Model and phase transition}

Fix spatial dimension \(d\geq1\). Let \(\mathbf{P}_{(m,x)}\) denote the law of
the simple symmetric random walk $S$ on \(\Z^d\), started from \(S_m=x\), and
let \(\mathbf{E}_{(m,x)}\) denote its expectation.
Let \(\omega:=(\omega(k,x))_{k\geq1,x\in\Z^d}\) be i.i.d.\ random variables with
probability \(\PP\) and expectation \(\E\), which represent the space-time
random environment (or disorder). For integer times \(0\leq m\leq n\), sites \(x,y\in\Z^d\),
and inverse temperature \(\beta>0\), the point-to-point and point-to-plane partition functions
of the directed polymer model are defined respectively by
\begin{gather}
 Z_{m,n}^{\beta,\omega}(x,y)
 :=\mathbf{E}_{(m,x)}\!\left[e^{\beta\sum_{k=m+1}^n\omega(k,S_k)}
                   \1_{\{S_n=y\}}\right],\label{eq:pointpoint}\\
\mbox{and} \quad  Z_{m,n}^{\beta,\omega}(x,\1) :=\sum_y Z_{m,n}^{\beta,\omega}(x,y).
 \label{eq:pointplane}
\end{gather}
For a polymer of length $N$ and started at the origin at time $0$, the polymer measure 
is defined by the following Gibbs change of measure for the random walk
\begin{equation}\label{eq:gibbs}
 \mathbf{P}_N^{\beta,\omega}(\mathrm{d}S)
 :=\mathbf{P}_{0,N}^{\beta,\omega}(0,\1)(\mathrm{d}S)
 :=\frac{e^{\beta\sum_{k=1}^N\omega(k,S_k)}}
        {Z_{0,N}^{\beta,\omega}(0,\1)}\mathbf{P}_{(0,0)}(\mathrm{d}S).
\end{equation}
We denote the associated expectation by
\(\mathbf{E}_N^{\beta,\omega}\), and simply write \(\mathbf{P}_N^{\omega}\) and
\(\mathbf{E}_N^{\omega}\) when the choice of $\beta$ is clear from the context. 
Note that $\mathbf{P}_N^{\omega}$ is well defined without any moment assumption on
the disorder $\omega$.

The annealed free energy of the model is defined by
\begin{equation}\label{eq:lambda}
 \lambda(\beta) :=\frac{1}{N} \log \E[Z_{0,N}^{\beta,\omega}(0,\1)]= \log\E[e^{\beta\omega(1,0)}]\in\R\cup\{\infty\}.
\end{equation}
We call \(\beta\) {\em admissible} if \(\lambda(\beta)<\infty\). In this case, we define
the normalized partition functions:
\begin{equation}\label{eq:normalized-partition}
 W_{m,n}^{\beta,\omega}(x,y)
 :=e^{-(n-m)\lambda(\beta)}Z_{m,n}^{\beta,\omega}(x,y),\qquad
 W_{m,n}^{\beta,\omega}(x,\1):=\sum_yW_{m,n}^{\beta,\omega}(x,y).
\end{equation}
For our main results when $\lambda(\beta)<\infty$, we further assume
\begin{equation}\label{eq:assumptions}
 \E[\omega(1,0)]=0,\qquad \E[\omega(1,0)^2]=1,
 \qquad \E[e^{a|\omega(1,0)|}]<\infty\quad\text{for some }a>0.
\end{equation}

At an admissible inverse temperature, \((W_{0,N}^{\beta,\omega}(0,\1))_{N\geq0}\)
is a nonnegative mean-one martingale with respect to the disorder up to
time \(N\), so it converges almost surely. By the zero-one law
\cite[Theorem~3.1]{Comets17}, the limit is either positive almost
surely (\emph{weak disorder}) or zero almost surely (\emph{strong disorder}).
The critical inverse temperature of the model is then defined by
\begin{equation}\label{eq:critical-point}
 \beta_c:=\sup\{\beta\geq0:\lambda(\beta)<\infty
                 \text{ and weak disorder holds at }\beta\}.
\end{equation}
In the set of $\beta$ with $\lambda(\beta)<\infty$, weak disorder holds below
\(\beta_c\) and strong disorder holds above it by the monotonicity argument of
\cite[Proposition~3.1]{Comets17}.
In weak disorder, polymer paths are diffusive
\cite{CometsYoshida06,Lacoin25Diffusivity}. There has been significant recent progress in 
sharpening our understanding of the weak disorder phase
\cite{JunkFluctuations,JunkLacoin25Tails,Junk25,JunkLacoinLocal26}, as well as its behaviour
at and near the critical point \cite{JunkLacoin26Bounded, JunkLacoin26, Lacoin26Smooth}.

Under \eqref{eq:assumptions}, at each admissible \(\beta\), the original
and normalized quenched free energies are given by
\begin{gather}
 f_N(\beta):=\frac1N\E[\log Z_{0,N}^{\beta,\omega}(0,\1)],\qquad
 f(\beta):=\lim_{N\to\infty}f_N(\beta)
 \overset{\mathrm{a.s.}}{\underset{L^1(\PP)}{=}}
 \lim_{N\to\infty}\frac1N\log Z_{0,N}^{\beta,\omega}(0,\1).
 \label{eq:raw-freeenergy}\\
 F_N(\beta):=f_N(\beta)-\lambda(\beta),\qquad
 F(\beta):=f(\beta)-\lambda(\beta).\label{eq:freeenergy}
\end{gather}
Superadditivity and Jensen's inequality give
\(0\leq f_N(\beta)\leq f(\beta)\leq\lambda(\beta)\).
The convergence in \eqref{eq:raw-freeenergy} follows from
\cite[Theorem~2.4(a) and Remark~5.3]{GeorgiouRassoulAghaSeppalainen16}:
it suffices that \(|\omega|\) has a finite \(p\)-th moment for some
\(p>d+1\), which follows from \eqref{eq:assumptions}.
For convergence under stronger exponential moment assumptions, see also
\cite[Theorem~2.1]{Comets17} and
\cite[Lemma~7.1]{LiuWatbled09}.

The regime \(F(\beta)<0\) is called the \emph{very strong disorder} phase. Since
\(N^{-1}\log W_{0,N}^{\beta,\omega}(0,\1)\to F(\beta)\) almost surely,
very strong disorder implies exponential decay of the normalized partition
function and hence strong disorder. In an important breakthrough, Junk and Lacoin proved the converse that 
strong disorder also implies very strong disorder, first for bounded disorder
\cite{JunkLacoin26Bounded}, and subsequently for general disorder  
under the assumption \(\lambda(t)<\infty\) for every \(t\in\R\)
\cite[Theorem~2.1]{JunkLacoin26}.

When \(\lambda(\beta)<\infty\), Theorem~\ref{thm:main} below proves
full-path overlap under the assumption \(F(\beta)<0\). To apply this
theorem throughout the strong disorder phase,
Proposition~\ref{prop:supercritical-gap} extends Junk and Lacoin's
implication from strong disorder to \(F(\beta)<0\)
\cite{JunkLacoin26Bounded, JunkLacoin26} to disorder satisfying
\eqref{eq:assumptions}. The result also covers the case where
\(\lambda(\beta)<\infty\) but \(\lambda(\beta')=\infty\) for every
\(\beta'>\beta\). Its proof will be given in Appendix~\ref{sec:phase}, which adapts
the arguments in \cite{JunkLacoin26}.

\begin{proposition}\label{prop:supercritical-gap}
Under \eqref{eq:assumptions}, at every admissible \(\beta>0\), i.e., $\lambda(\beta)<\infty$,
strong disorder holds if and only if \(F(\beta)<0\).
\end{proposition}

\subsection{Main results on full-path overlap}

For two random walk paths \(S,\tilde S\), their overlap per unit time on a time interval
\(I=[a,b]\cap\Z\), with \(1\leq a\leq b\leq N\), is defined by
\begin{equation}\label{eq:two-path-overlap}
 R_I(S,\tilde S):=\frac1{|I|}\sum_{k\in I}\1_{\{S_k=\tilde S_k\}}.
\end{equation}
Write \(\mathbf{P}_N^\omega(k,x):=\mathbf{P}_N^\omega(S_k=x)\) for the polymer
visit probability at time \(k\). For fixed \(\omega\), the
expected overlap of two independent samples from \(\mathbf{P}_N^\omega\), first
at a fixed time and then on an interval of times, is defined by
\begin{equation}\label{eq:overlap}
 R_{N,k}^\omega:=\sum_x\mathbf{P}_N^\omega(k,x)^2,\qquad
 R_{N,I}^\omega:=\frac1{|I|}\sum_{k\in I}R_{N,k}^\omega,
 \qquad R_N^\omega:=R_{N,\{1,\ldots,N\}}^\omega.
\end{equation}
Thus \(R_{N,I}^\omega=\int R_I(S,\tilde S)\,\mathbf{P}_N^\omega(\mathrm{d}S)
\mathbf{P}_N^\omega(\mathrm{d}\tilde S)\), and \(R_N^\omega\) is the expected
full-path overlap. 

Most of previous path localization results concern the endpoint overlap
\(R_{N,N}^\omega\) as \(N\to\infty\). Carmona and Hu~\cite{CarmonaHu02}
characterized the strong disorder phase for Gaussian disorder by the divergence of
the sum of these overlaps over successive time horizons. Comets, Shiga and
Yoshida~\cite[Theorem~2.1]{CometsShigaYoshida03} proved the analogous result under the assumption
that the disorder has exponential moments of all orders.
Bates and Chatterjee~\cite[Theorem~1.1 and proof of Theorem~6.3(a)]{BatesChatterjeeEndpoint20} proved
that, under suitable exponential moment assumptions and throughout the very strong 
disorder regime, for every \(\delta>0\), there exists \(\varepsilon>0\) such that almost
surely, the following holds for all large \(N\):
\[
 \frac1N\sum_{n=1}^N\sum_{x:\,\mathbf{P}_n^\omega(n,x)>\varepsilon}
 \mathbf{P}_n^\omega(n,x)\geq1-\delta.
\]
Thus under this Ces\`aro average over the time horizons, sites with probability
exceeding \(\varepsilon\) carry almost all endpoint probability.
When \(\lambda(\beta)=\infty\), Vargas~\cite[Theorem~3.2 and Corollary~3.3]{Vargas07}
had earlier proved a corresponding bound with high probability under additional tail
assumptions, using a slight variant of the polymer endpoint overlap.
See also \cite[Theorem~1.2]{BatesChatterjeeEndpoint20} for geometric localization
and \cite{Bates18} for extensions to general reference walks.

Results on the full-path overlap \(R_N^\omega\) are more limited.
For i.i.d.\ Gaussian disorder, Carmona and Hu~\cite[Lemma~7.1]{CarmonaHu02}
obtained via Gaussian integration by parts the identity
\[
 -F_N'(\beta)=\beta\E[R_N^\omega].
\]
At points where \(F(\beta)\) is differentiable, this gives
\(\lim_{N\to\infty}\E[R_N^\omega]=-F'(\beta)/\beta\)
\cite[proof of Theorem~6.1, Step~1]{Comets17} and
\cite[Corollary~3.10]{BatesChatterjee20}, so \(F'(\beta)<0\) implies
positive expected full-path overlap in the infinite volume limit.
Comets~\cite[Conjecture~6.1]{Comets17} conjectured that for Gaussian disorder,
whenever \(F(\beta)<0\), \(F\) is differentiable at \(\beta\) and \(F'(\beta)<0\).
Bates and Chatterjee~\cite[Section~1.3]{BatesChatterjee20} raised the question
whether \(F(\beta)<0\) implies \(F'(\beta)<0\) at points where \(F\) is differentiable.
We prove this implication for general disorder in Proposition~\ref{prop:gap}.
See also \cite{CometsCranston13,CometsYoshida13}
for related results on full-path overlap in continuous-time polymer models.
In particular, the analogue of Proposition~\ref{prop:gap} for Brownian polymers
in a Poissonian environment was conjectured in \cite[Conjecture~3.3.2]{CometsYoshida13}.

For a family of bounded disorder distributions,
Chatterjee~\cite[Theorem~1.5]{Chatterjee19} proved full-path localization
for all sufficiently large \(\beta\), namely that \(R_N^\omega\) is
bounded away from zero in \(\PP\)-probability, uniformly in $N$ large.
David~\cite{David20} extended Chatterjee's approach to certain unbounded
disorder distributions at low temperature.
For Gaussian disorder, at points \(\beta>0\) where \(F(\beta)\) is
differentiable with \(F'(\beta)<0\), Bates and Chatterjee~\cite[Theorem~1.5]{BatesChatterjee20}
proved that \(R_N^\omega\) is bounded away from zero in \(\PP\)-probability,
and Bates~\cite[Theorem~1.3]{Bates21} extended this conclusion to
\(R_{N,I}^\omega\), simultaneously over all intervals $I$ of length at least
\(\eta N\) and for every fixed \(\eta\in(0,1]\).

We are now ready to state our main result, which extends the full-path overlap
results of \cite{Chatterjee19, BatesChatterjee20, Bates21} described above to 
general disorder and to the entire supercritical regime. Theorem \ref{thm:main} allows two 
alternative assumptions on the disorder law and $\beta$: either $\lambda(\beta)=\infty$;  
or $\lambda(\beta)<\infty$, $\lambda(t)$ is finite for $t$ close to $0$, and $\beta$ is in 
the strong disorder phase. 

\begin{theorem}[Full-path overlap]\label{thm:main}
Fix \(d\geq1\),  i.i.d.\ disorder $\omega$, and \(\beta>0\).
\begin{enumerate}
\item Suppose that either
\begin{enumerate}
\item \(\lambda(\beta)=\infty\); or
\item \eqref{eq:assumptions} holds, \(\lambda(\beta)<\infty\), and 
$\beta$ is in the strong disorder regime.
\end{enumerate}
Then, for every fixed \(\eta\in(0,1]\),
\begin{equation}\label{eq:positive}
 \lim_{\delta\downarrow0}\limsup_{N\to\infty}
 \PP\!\left(
 \min_{\substack{\text{interval} \ I\subseteq\{1,\ldots,N\}\\
                  |I|\geq\eta N}} R_{N,I}^\omega\leq\delta\right)=0.
\end{equation}
\item Suppose that \eqref{eq:assumptions} holds,
\(\lambda(\beta)<\infty\), and \(F(\beta)=0\). Then
\begin{equation}\label{eq:zero}
 \lim_{N\to\infty}\E[R_N^\omega]=0.
\end{equation}
\end{enumerate}
\end{theorem}
\noindent
Note that \eqref{eq:positive} applied to \(\eta=1\) shows that the full-path overlap is bounded away from $0$
uniformly in $N$ large.

Theorem~\ref{thm:main} controls the expected overlap between two independently 
sampled polymer paths in a given disorder $\omega$. A stronger statement is
that, with high probability w.r.t.\ both the disorder and the polymer measure, the
sampled polymer path will have significant overlap (on each interval of length
at least $\eta N$ for a fixed $\eta>0$) with at least one path in a finite collection of favorite
paths chosen according to $\omega$ and $\eta$. For Gaussian disorder, if \(F\) is differentiable at \(\beta\)
with \(F'(\beta)<0\), Bates and Chatterjee~\cite[Theorem~1.7]{BatesChatterjee20}
proved the corresponding statement for overlap over the entire time horizon.
Under the same assumptions, Bates~\cite[Theorem~1.3]{Bates21} extended it to overlap
with the same chosen path on every interval of length at least \(\eta N\). We extend this
conclusion under the same assumptions as in Theorem~\ref{thm:main}(1).

\begin{theorem}[Full-path overlap with a favorite path]\label{thm:favorites}
Assume either (a) or (b) of Theorem~\ref{thm:main}~(1).
For every \(\eta,\varepsilon\in(0,1)\), there are deterministic
\(J,N_0\in\mathbb N\) and \(\delta>0\), such that for every
\(N\geq N_0\), with disorder probability at least \(1-\varepsilon\),
there exist nearest-neighbor paths \(S^1,\ldots,S^J\),
all started at the origin, for which
\begin{equation}\label{eq:favorites}
 \mathbf{P}_N^\omega\!\left(
 \bigcup_{j=1}^J
 \bigcap_{\substack{\text{interval} \ I\subseteq\{1,\ldots,N\}\\
                         |I|\geq\eta N}}
 \{S:R_I(S,S^j)\geq\delta\}\right)\geq1-\varepsilon.
\end{equation}
\end{theorem}
\noindent
Note that \(J\) is independent of \(N\), while the paths $(S^j)_{1\leq j\leq J}$
themselves may depend on \(\omega\) and \(N\). For each sampled path \(S\)
in the event in \eqref{eq:favorites}, there is at least one path $S^j$ which has non-trivial overlap
with $S$ on all intervals. 

\begin{remark}[Scaling limits]\label{rem:scaling-atoms}
The full-path overlap result in Theorem~\ref{thm:main}(1) imposes constraints on potential continuum limits
of the quenched polymer measure, and in particular, rules out Wiener measure as a limit. Here is a sketch
of the argument. Let 
\(Q_N^\omega\) denote the quenched law of the rescaled random walk path (linearly interpolated
between consecutive integer times), such that time is scaled by a factor $N$ and space scaled 
by a factor $a_N$ for some deterministic sequence \(a_N\to\infty\). Suppose that, as random measures on 
$C([0,1])$, \(Q_N^\omega\) converges along a subsequence to a random probability measure
 \(Q\). Then we claim that a.s., its marginal \(Q_t\) at time $t$ have atoms for a positive fraction of times.
  
To see this, sample two independent paths \(S,\tilde S\) with law \(\mathbf{P}_N^\omega\) and an independent
time $k$ uniformly in \(\{1,\ldots,N\}\). The law \(\nu_N^\omega\) of \(|S_k-\tilde S_k|/a_N\) satisfies
\(\nu_N^\omega(\{0\})=R_N^\omega\). As random probability measures on $[0,\infty)$, \(\nu_N^\omega\) 
converge in distribution to the random distribution \(\nu\) defined in the same way from the random
path measure \(Q\). The bound on $R_N^\omega$ given in Theorem~\ref{thm:main}, which is uniform for large
$N$, then implies that almost surely, $\nu$ has positive mass at $0$ as well, which is only possible
if $Q_t$ has atoms at a positive fraction of times. 
\end{remark}

\subsection{Proof heuristics}\label{sec:proof-ideas}

We sketch here the heuristics behind the proof of Theorem~\ref{thm:main}.
First consider the case where \eqref{eq:assumptions} holds and \(\beta>0\)
lies in the interior of the domain of \(\lambda\). A key step in our proof is
Proposition~\ref{prop:gap}, which shows that a strict gap between the quenched
and annealed free energies implies a strict gap between their derivatives 
(or right derivatives), namely,
\[
 F(\beta)<0\quad\Longrightarrow\quad -F'_+(\beta)=\lambda'(\beta)-f'_+(\beta)>0.
\]
For Gaussian disorder, this establishes the strict inequality conjectured by
Comets~\cite[Conjecture~6.1]{Comets17} (see also \cite[Section~1.3]{BatesChatterjee20}).
Proposition~\ref{prop:supercritical-gap} extends Junk and Lacoin's result~\cite{JunkLacoin26,JunkLacoin26Bounded}
that strong disorder implies \(F(\beta)<0\), to the weaker moment assumption
\eqref{eq:assumptions}, which is of independent interest.

To see the probabilistic significance of a strict gap between $\lambda'(\beta)$ and $f'(\beta)$,
recall that \(\lambda'(\beta)\) is the mean of the disorder under the exponentially
tilted law with weight \(e^{\beta\omega-\lambda(\beta)}\). On the other hand, when
\(f\) is differentiable at \(\beta\), the average disorder
\(\frac1N\sum_{k=1}^N\omega(k,S_k)\) seen along a typical polymer path is close
to \(f'(\beta)\) (see Lemma~\ref{lem:path-disorder}). Thus \(F'(\beta)<0\) implies
that, with high probability under the joint law of the disorder and the polymer
path, this average is smaller than \(\lambda'(\beta)\) by a fixed positive amount.
The same conclusion holds at points of non-differentiability by the upper bound
in Lemma~\ref{lem:path-disorder}.

Let us now explain why this is incompatible with the full-path overlap
\(R_N^\omega\) being arbitrarily small with non-vanishing probability.
Given the disorder \(\omega\), sample two independent polymer paths \(S\) and
\(\tilde S\). Conditional on \(S\), denote the probability that \(\tilde S\) meets
\(S\) at time \(k\) by \(\mathbf{P}_N^\omega(k,S_k)\) (see \eqref{eq:polymer-visit-probability}).
Hence, as in \eqref{eq:conditional-overlap},
\[
 R_N^\omega=\mathbf{E}_N^\omega[r(S)],\qquad
 r(S):=\frac1N\sum_{k=1}^N\mathbf{P}_N^\omega(k,S_k).
\]
If \(R_N^\omega\) is small, then with high probability under the polymer measure,
\(r(S)\) is small. Consequently, for most sites along $S$, the polymer visit probability 
\(\mathbf{P}_N^\omega(k,S_k)\) is small. 

Heuristically, if a site \((k,x)\) has a small polymer visit probability \(\mathbf{P}_N^\omega(k,x)\), then
the partition function depends very little on \(\omega(k,x)\), while the Gibbs
weight of every path visiting \((k,x)\) contains the factor \(e^{\beta\omega(k,x)}\).
Therefore, under the joint law of the disorder and the polymer path, conditioning
on \(S_k=x\) approximately tilts the law of \(\omega(k,x)\) by
\(e^{\beta\omega(k,x)-\lambda(\beta)}\) (see \eqref{eq:one-site-conditional-law}
and the discussion following it). This suggests that the average disorder seen
along a polymer path with small \(r(S)\) should be close to \(\lambda'(\beta)\).
If such paths occurred with non-vanishing probability, this would contradict
the upper bound in Lemma~\ref{lem:path-disorder}, since \(f'_+(\beta)<\lambda'(\beta)\).

The same heuristic applies when we restrict the overlap to a time interval of length proportional to \(N\).
When \(\lambda(\beta)=\infty\), the proof is even simpler because heuristically, exponential tilting in this case sends the disorder 
to $\infty$ in distribution (see \eqref{eq:one-site-conditional-law}
and Lemma~\ref{lem:infinite-site}). 

Let us now return to the proof of Proposition~\ref{prop:gap}. The key idea is to
bound \(-F_N'(\beta)\) from below and \(-F_N(\beta)\) from above in terms of the
expected full-path overlap (Lemmas~\ref{lem:response} and~\ref{lem:deletion}).
The proof of Lemma~\ref{lem:response} is based on an elementary but highly non-trivial
calculation involving two independent copies of the disorder at a single site
(see \eqref{eq:twocopy}). The proof of Lemma~\ref{lem:deletion} starts with the
standard telescopic decomposition \eqref{eq:telescoping} of the expected log
partition function, which naturally leads to a bound in terms of the polymer
end-point overlap (see Remark~\ref{rem:endpointcomparison}). To obtain a bound
in terms of the full-path overlap, we use a convexity argument from
\cite[Corollary~1]{Junk20} to compare the effect of removing disorder at the
terminal time with that of removing disorder at an earlier time, and then
average over all times (see \eqref{eq:compression}--\eqref{eq:316}).

As noted before, to show that the full-path overlap \(R_N^\omega\) is bounded
away from \(0\) with high probability, it suffices to prove the same for the
conditional overlap \(r(S)\) under the joint law of the disorder and the polymer
path. Even if paths with small \(r(S)\) occur with non-vanishing probability,
the expected average disorder seen along the polymer path may still be well below
\(\lambda'(\beta)\) due to the contribution from other paths. We therefore
introduce a weight factor \(w_\delta(S):=(r(S)+\delta)^{-a}\) that gives more
weight to paths with small \(r(S)\). If \(r(S)\) can be arbitrarily small with
probability bounded away from zero, then whatever is the choice of \(a>0\), the weighted
measure will concentrate on paths with small \(r(S)\) as \(\delta\downarrow0\).
The key observation is that for \(a>0\) sufficiently small, the approximate
exponential tilting argument still applies (see \eqref{eq:direct-weighted-probability}).
We can then derive a contradiction by comparing upper and lower bounds on the
expected average disorder along the polymer path under the weighted measure
(see \eqref{eq:direct-weighted-upper}--\eqref{eq:direct-weight-limit}).
The bounds on $r(S)$ (Propositions~\ref{prop:infinite-conditional}
and~\ref{prop:direct-conditional-overlap}) also allow us to prove
Theorem~\ref{thm:favorites} by following the path-splicing construction of
\cite[Section~3]{Bates21}.

Lastly, we make a brief comparison with earlier proofs of full-path localization.
To rule out small overlap, Chatterjee~\cite{Chatterjee19} also derives
incompatible bounds on an average along the polymer path. He averages a
function of the disorder that arises from integration by parts. His estimates
use the boundedness of the disorder and suitable conditions on its density.
David~\cite{David20} adapts this approach to certain unbounded disorder
distributions. For Gaussian disorder, Bates and Chatterjee~\cite[Theorem~1.4
and Section~2.2]{BatesChatterjee20} assume \(F'(\beta)<0\) and study how
successive Gaussian perturbations of the disorder affect the probability of
paths with small conditional overlap. In our proof, we give such paths more
weight directly through \(w_\delta(S)\) and analyze how this affects the law
of the disorder at a single visited site.

\subsection{Organization of the paper}
We first prove Theorem~\ref{thm:main} for the case of infinite
annealed free energy $\lambda(\beta)=\infty$ in Section~\ref{sec:infinite}, because the proof is simpler
and already contains some of the key ideas. In Section~\ref{sec:perturbation},
we show that \(F(\beta)<0\) implies \(F'_+(\beta)<0\) when \(\beta\) lies in
the interior of the domain of \(\lambda\) (Proposition~\ref{prop:gap}).
In Section~\ref{sec:intervals}, we complete the proof of Theorem~\ref{thm:main}
for the case of $\lambda(\beta)<\infty$, with the boundary case treated
in Section~\ref{sec:boundary}. In Section~\ref{sec:favorites}, we prove
Theorem~\ref{thm:favorites} on localization among finitely many favorite paths
using the bounds on the conditional overlap developed in Sections~\ref{sec:infinite}
and~\ref{sec:intervals}. Lastly, in Appendix~\ref{sec:phase}, we prove
Proposition~\ref{prop:supercritical-gap} on the equivalence of strong and
very strong disorder under assumption \eqref{eq:assumptions}.

\section{Proof of Theorem~\ref{thm:main} for infinite annealed free energy}\label{sec:infinite}
In this section, we prove Theorem~\ref{thm:main} for the case that 
the annealed free energy \(\lambda(\beta)=\infty\). The heuristic for the full-path
overlap being bounded away from $0$ was sketched in Section \ref{sec:proof-ideas}.
We now make the heuristic rigorous in this simpler setting. 

Given disorder realization \(\omega\), let \(\tilde S\) be sampled according to the polymer
measure \(\mathbf{P}_N^\omega\). Define the {\em polymer visit probability} by
\begin{equation}\label{eq:polymer-visit-probability}
 \mathbf{P}_N^\omega(k,x):=\mathbf{P}_N^\omega(\tilde S_k=x),
 \qquad 1\leq k\leq N,\quad x\in\Z^d.
\end{equation}
For a fixed path \(S\) of length \(N\) and an interval \(I\subseteq\{1,\ldots,N\}\),
we then define the conditional overlap of \(S\) on \(I\) (see also \cite{Chatterjee19, BatesChatterjee20}) by
\begin{equation}\label{eq:conditional-overlap}
 r_{N,I}^\omega(S):=\mathbf{E}_N^\omega[R_I(S,\tilde S)]
 =\frac1{|I|}\sum_{k\in I}\mathbf{P}_N^\omega(k,S_k),
\end{equation}
where $\mathbf{P}_N^\omega(k,S_k)$ is just $ \mathbf{P}_N^\omega(k,x)$ evaluated at $x=S_k$.
Note that \(R_{N,I}^\omega=\mathbf{E}_N^\omega[r_{N,I}^\omega(S)]\), which allows us to
control $R_{N,I}^\omega$ in terms of $r_{N,I}^\omega(S)$. In particular, we can reduce 
\eqref{eq:positive} to an analogous bound in terms of $r_{N,I}^\omega(S)$.

Note that if \(R_{N,I}^\omega=\mathbf{E}_N^\omega[r_{N,I}^\omega(S)]\leq\delta\) for \(\delta>0\), 
then by Markov's inequality, we have
$$
\mathbf{P}_N^\omega(r_{N,I}^\omega(S)\leq2\delta) = 1 - \mathbf{P}_N^\omega(r_{N,I}^\omega(S)>2\delta) \geq1/2.
$$
Therefore the event $\{R_{N,I}^\omega \leq \delta\}$ is contained in the event $\{\mathbf{P}_N^\omega(r_{N,I}^\omega(S)\leq2\delta) \geq 1/2\}$. For fixed \(\eta\in(0,1]\), taking union of these events over intervals
\(I\subseteq\{1,\ldots,N\}\) of length at least \(\eta N\) then gives
\begin{equation}\label{eq:infinite-mean-from-conditional}
\begin{aligned}
 \PP\!\left(\min_I R_{N,I}^\omega\leq\delta\right)
& \leq \PP\!\left( \bigcup_I \big\{\mathbf{P}_N^\omega(r_{N,I}^\omega(S)\leq2\delta) \geq 1/2\big\} \right) \\ 
& \leq \PP\!\left( \mathbf{P}_N^\omega\left(\min_I r_{N,I}^\omega(S)\leq2\delta\right) \geq 1/2 \right) \\ 
& \leq 2\E\!\left[\mathbf{P}_N^\omega\!\left( \min_I r_{N,I}^\omega(S)\leq2\delta\right)\right].
\end{aligned}
\end{equation}
Using this bound, we see that Theorem~\ref{thm:main}(1)(a) is implied by the following proposition. 

\begin{proposition}[Bounds on conditional overlap] \label{prop:infinite-conditional}
For each \(\eta\in(0,1]\), we have
\begin{equation}\label{eq:infinite-conditional}
 \lim_{\delta\downarrow0}\sup_{N\geq1}
 \E\!\left[\mathbf{P}_N^\omega\!\left(
 \min_I r_{N,I}^\omega(S)\leq\delta\right)\right]=0,
\end{equation}
where $\min_I$ takes the minimum over all intervals
\(I\subseteq\{1,\ldots,N\}\) of length at least \(\eta N\).
\end{proposition}
\noindent 
This estimate will also be used in Section~\ref{sec:favorite-construction} to prove Theorem~\ref{thm:favorites} for the case $\lambda(\beta)=\infty$. 

By its definition in \eqref{eq:conditional-overlap}, if $r_{N,I}^\omega(S)$
is small, then for most \(k\in I\), the polymer visit probability
\(\mathbf{P}_N^\omega(k,S_k)\) is small. To see how this affects the distribution of 
the disorder when we condition on the polymer path $S$ visiting such a point, let us 
fix a site \((k,x)\) and the realization of the disorder
at all other sites. Let $\alpha$ be the probability that the polymer visits
$(k, x)$ under a modified polymer measure, where disorder at $(k, x)$ is 
removed (i.e., replacing $\omega(k, x)$ by $0$). Denoting by
\(Y(k,x):=e^{\beta\omega(k,x)}\), the Gibbs factor associated with $\omega(k, x)$,
we then have
\begin{equation}\label{eq:one-site-visit-probability}
 \mathbf{P}_N^\omega(k,x)=\frac{\alpha Y(k,x)}{1-\alpha+\alpha Y(k,x)}.
\end{equation}

Let us first sample the disorder under \(\PP\) and then a path \(S\) under \(\mathbf{P}_N^\omega\). Assume
\(\alpha>0\). With all disorder variables outside $(k, x)$ fixed and
conditional on \(S_k=x\), the law of \(\omega(k,x)\) is tilted with
density 
\begin{equation}\label{eq:one-site-conditional-law}
 \frac{\mathbf{P}_N^\omega(k,x)}
      {\E_{(k,x)}[\mathbf{P}_N^\omega(k,x)]}
 =\frac{Y(k,x)/(1-\alpha+\alpha Y(k,x))}
       {\E_{(k,x)}[Y(k,x)/(1-\alpha+\alpha Y(k,x))]},
\end{equation}
where \(\E_{(k,x)}\) denotes expectation w.r.t.\ \(\omega(k,x)\). The key observation underlying our heuristic is that,
if $\lambda(\beta)<\infty$, then as $\alpha\downarrow 0$, the density converges to $e^{\beta \omega(k, x)-\lambda(\beta)}$ with
mean $\lambda'(\beta)$. If $\lambda(\beta)=\infty$, then as $\alpha\downarrow 0$, the disorder under the tilting converges
in distribution to $\infty$. In particular, the probability that $\omega(k, x)$ remains bounded by any fixed constant $K$ will go
to $0$ as $\alpha\downarrow 0$. This is the content of the following lemma.  

\begin{lemma}[Small visit probability leads to large disorder]\label{lem:infinite-site}
For each fixed \(K\in\R\), there is a function
\(\varepsilon_K(u)\to0\) as \(u\downarrow0\) such that for all
\(0<u<1\), \(N\geq1\) and \(1\leq k\leq N\), 
\begin{equation}\label{eq:infinite-sampled-site}
 \E \mathbf{E}_N^\omega \left[ 1_{\{
 \omega(k,S_k)\leq K, \, \mathbf{P}_N^\omega(k,S_k)\leq u\}} \right]
 \leq\varepsilon_K(u).
\end{equation}
\end{lemma}
Lemma \ref{lem:infinite-site} shows that, under the joint law of the disorder and the polymer measure,
it is unlikely that at a given time \(k\), the polymer \(S\) visits a site with both a small visit probability
\(\mathbf{P}_N^\omega(k,S_k)\) and disorder value at most \(K\), for any fixed \(K\).
If the conditional overlap \(r^\omega_{N,I}(S)\) is small, then for most \(k\in I\), the polymer
visit probability \(\mathbf{P}_N^\omega(k,S_k)\) is small. To rule this out for intervals of length
at least \(\eta N\), it therefore suffices to show that, for \(K\) large, it is unlikely that there exists
a random walk path that visits sites with disorder above \(K\) for more than a small fraction of the time.
This follows from an elementary large deviation estimate.

Let \(\mathcal P_N\) be the set of nearest-neighbor paths of length \(N\)
started at the origin. For \(K\in\R\), let
\[
 \rho_N^\omega(K):=\max_{S\in\mathcal P_N}
       \frac1N\sum_{k=1}^N\1_{\{\omega(k,S_k)>K\}}
\]
denote the maximal time fraction of seeing disorder above \(K\) among all random walk paths.

\begin{lemma}[Large disorder is rare along paths]\label{lem:large-disorder-visits}
\begin{equation}\label{eq:large-sites-vanish}
 \lim_{K\to\infty}\sup_{N\geq1}\E[\rho_N^\omega(K)]=0.
\end{equation}
\end{lemma}
\noindent
Lemma~\ref{lem:large-disorder-visits} says that for $K$ large, the polymer path $S$ mostly visits sites with disorder value
below $K$. We are now ready to combine it with Lemma \ref{lem:infinite-site} to deduce Proposition \ref{prop:infinite-conditional}.
\medskip

\begin{proof}[Proof of Proposition~\ref{prop:infinite-conditional}]
Fix \(0<u<1\). If \(r_{N,I}^\omega(S)\leq u/2\) on some interval $I$
of length at least \(\eta N\), then for at least half of $k\in I$, the polymer
visit probability $\mathbf{P}_N^\omega(k,S_k)\leq u$. Such times account
for at least \(\eta/2\) fraction of the full time interval $\{1, 2, \ldots, N\}$. 
Therefore the event $\{ \min_I r_{N,I}^\omega(S)\leq u/2\}$ is contained
in the event that $\big\{|\{k: \mathbf{P}_N^\omega(k,S_k)\leq u\}|\geq \eta N/2\big\}$.
Applying Markov's inequality and averaging over the disorder then gives
\[
 \begin{aligned}
 \E\!\left[\mathbf{P}_N^\omega\!\left(
    \min_I r_{N,I}^\omega(S)\leq u/2\right)\right]
 & \leq\frac{2}{\eta N}\sum_{k=1}^N
    \E\mathbf{E}_N^\omega \left[ 1_{\{
       \mathbf{P}_N^\omega(k,S_k)\leq u\}} \right]\\
 & \leq\frac{2}{\eta N}\sum_{k=1}^N \E\mathbf{E}_N^\omega \left[ 1_{\{\omega(k, S_k)>K\}}  + 1_{\{\omega(k, S_k)\leq K,
       \mathbf{P}_N^\omega(k,S_k)\leq u\}}  \right] \\         
 &\leq\frac{2}{\eta}
    \bigl(\E[\rho_N^\omega(K)]+\varepsilon_K(u)\bigr),
 \end{aligned}
\]
where we applied Lemmas \ref{lem:large-disorder-visits} and \ref{lem:infinite-site} in the last inequality. 
First choosing $K$ large and then sending \(u:=2\delta\downarrow 0\) proves \eqref{eq:infinite-conditional}.
\end{proof}

\subsection{Proof of Lemma~\ref{lem:infinite-site}}\label{sec:infinite-site-proof}
Fix \(N,k\) and \(0<u<1\). Decomposing the left-hand side of
\eqref{eq:infinite-sampled-site} according to \(S_k=x, x\in \Z^d\), and integrating out the polymer measure gives
\[
\E\mathbf{E}_N^\omega\!\left[
   \1_{\{\omega(k,S_k)\leq K,\,
          \mathbf{P}_N^\omega(k,S_k)\leq u\}}\right]
 =\sum_x\E\!\left[
   \E_{(k,x)}\!\left[\mathbf{P}_N^\omega(k,x)
     \1_{\{\omega(k,x)\leq K,\,
            \mathbf{P}_N^\omega(k,x)\leq u\}}\right]\right].
\]
For each such \(x\), fix the disorder outside \((k,x)\). By \eqref{eq:one-site-conditional-law},
\begin{equation}\label{eq:infinite-site-ratio}
\frac{\E_{(k,x)}\!\left[\mathbf{P}_N^\omega(k,x)
       \1_{\{\omega(k,x)\leq K,\,
              \mathbf{P}_N^\omega(k,x)\leq u\}}\right]}
        {\E_{(k,x)}[\mathbf{P}_N^\omega(k,x)]}
 =\frac{\E_{(k,x)}\!\left[
      \dfrac{Y(k,x)}{1-\alpha+\alpha Y(k,x)}
      \1_{\{\omega(k,x)\leq K,\,
             \mathbf{P}_N^\omega(k,x)\leq u\}}\right]}
        {\E_{(k,x)}\!\left[
      \dfrac{Y(k,x)}{1-\alpha+\alpha Y(k,x)}\right]}.
\end{equation}
It suffices to bound this ratio by \(\varepsilon_K(u)\to0\) uniformly in 
\(x\) and the disorder outside $(x, k)$, since 
\[
 \sum_x\E\!\left[\E_{(k,x)}[\mathbf{P}_N^\omega(k,x)]\right]
 =\E\!\left[\sum_x\mathbf{P}_N^\omega(k,x)\right]=1.
\]

We will bound \eqref{eq:infinite-site-ratio} based on
the value of $\alpha$, which depends only on the disorder outside $(k, x)$.
For \(0<\alpha\leq u/2\), we use the condition \(\omega(k,x)\leq K\) to bound
the right hand side of \eqref{eq:infinite-site-ratio} by
\begin{equation}\label{eq:infinite-site-small-alpha}
 \frac{\E_{(k,x)}[Y(k,x)\1_{\{Y(k,x)\leq e^{\beta K}\}}/
                         (1-\alpha+\alpha Y(k,x))]}
      {\E_{(k,x)}[Y(k,x)/(1-\alpha+\alpha Y(k,x))]}
 \leq \frac{2e^{\beta K}}
             {\E_{(k,x)}[Y(k,x)/(1+Y(k,x) \cdot u/2)]},
\end{equation}
where we also used \(1-\alpha+\alpha Y(k,x)\geq 1-u/2 \geq 1/2\) to bound the numerator and 
we used  \(1-\alpha+\alpha Y(k,x)\leq1+ Y(k,x)\cdot u/2\) to bound the denominator. Note that
since we are assuming $\E_{(k,x)}[Y(k,x)]=e^{\lambda(\beta)}=\infty$, the bound tends to $0$ as
$u \downarrow 0$ because the denominator $\E_{(k,x)}[Y(k,x)/(1+Y(k,x) \cdot u/2)]$ 
converges to $\E_{(k,x)}[Y(k,x)]=\infty$.

For \(\alpha>u/2\), we bound the left hand side of \eqref{eq:infinite-site-ratio} by observing
that its numerator is bounded by $u$, while in its denominator, $\mathbf{P}_N^\omega(k,x)$
is increasing in $\alpha$ as can be seen from its definition in \eqref{eq:one-site-visit-probability}.
Therefore the left hand side of  \eqref{eq:infinite-site-ratio} can be bounded by 
\[
 \frac{\E_{(k,x)}[\mathbf{P}_N^\omega(k,x)
             \1_{\{\mathbf{P}_N^\omega(k,x)\leq u\}}]}
      {\E_{(k,x)}[\mathbf{P}_N^\omega(k,x)]}
\leq \frac{u}{\E_{(k,x)}\left[\frac{Y(k,x)\cdot u/2}{1 - u/2 + Y(k,x)\cdot u/2}\right]} 
\leq \frac{2}{\E_{(k,x)}\left[\frac{Y(k,x)}{1+ Y(k,x)\cdot u/2}\right]},
\]
which is only a function of $u$ and tends to $0$ as $u\downarrow 0$ since $\E_{(k,x)}[Y(k,x)]=\infty$.
Combined with the bound for the case $0<\alpha \leq u/2$, this concludes the proof of Lemma
\ref{lem:infinite-site}. 
\qed

\subsection{Proof of Lemma~\ref{lem:large-disorder-visits}}\label{sec:infinite-counting-proof}
Fix \(\varepsilon\in(0,1)\). Along any deterministic path $S$, 
$$
\PP\left(\frac{1}{N} \sum_{k=1}^N\1_{\{\omega(k,S_k)>K\}} \geq \varepsilon \right) \leq 2^N \PP(\omega(1,0)>K)^{\varepsilon N}
$$
by a union bound over all subsets of the time interval $\{1, \ldots, N\}$ when the disorder $\omega(k, S_k)$ exceeds 
$K$. Since there are only $(2d)^N$ many nearest neighbour random walk paths, we can bound
\begin{equation}\label{eq:large-sites-path-count}
 \PP(\rho_N^\omega(K)>\varepsilon) = \PP\left(\max_{S\in\mathcal P_N}
       \frac1N\sum_{k=1}^N\1_{\{\omega(k,S_k)>K\}} >\varepsilon \right)
 \leq (4d)^N \PP(\omega(1,0)>K)^{\varepsilon N}.
\end{equation}
By choosing \(K\) large enough such that \(4d\,\PP(\omega(1,0)>K)^\varepsilon<1\), and using the fact that \(0\leq\rho_N^\omega(K)\leq1\), 
we obtain
\[
 \begin{aligned}
 \E[\rho_N^\omega(K)]
 \leq\varepsilon+\PP(\rho_N^\omega(K)>\varepsilon)
 \leq\varepsilon+(4d\,\PP(\omega(1,0)>K)^\varepsilon)^N \leq \varepsilon+4d\,\PP(\omega(1,0)>K)^\varepsilon.
 \end{aligned}
\]
Taking the supremum over \(N\), then letting \(K\to\infty\) and \(\varepsilon\downarrow0\),
proves \eqref{eq:large-sites-vanish}.
\qed

\section{From a gap in free energy to a gap in free energy derivatives}\label{sec:perturbation}

We now assume \eqref{eq:assumptions} and consider the case of finite annealed free energy 
$\lambda(\beta)<\infty$, with particular interest in the case
$F(\beta)=f(\beta)-\lambda(\beta)<0$.
Let us recall the heuristic from Section~\ref{sec:proof-ideas}: the average disorder along a typical polymer 
path is approximately $f'(\beta)$ (or bounded by $f'_+(\beta)$), while small full-path
overlap tilts the law of most disorder seen along a sampled polymer path approximately by \(e^{\beta\omega-\lambda(\beta)}\), 
which has mean $\lambda'(\beta)$. So to derive a contradiction, the first step is to derive a strict gap
between the  derivatives of the quenched and annealed free energies.
For Gaussian disorder, this strict gap was conjectured by
Comets~\cite[Conjecture~6.1]{Comets17} (see also \cite[Section~1.3]{BatesChatterjee20}).
For bounded disorder, the same strict gap also follows from Junk's
comparison results~\cite[Theorem~2.6]{Junk23} and~\cite[Corollary~2]{Junk20},
as explained in Remark~\ref{rem:junk-temperature} below.

\begin{proposition}\label{prop:gap}
Assume \eqref{eq:assumptions}, and let $\beta$ lie in the interior of the domain of $\lambda(\cdot)$. 
If \(F(\beta)<0\), then
\begin{equation}\label{eq:gap}
 \lambda'(\beta)-f'_+(\beta)=-F'_+(\beta)>0.
\end{equation}
\end{proposition} 
\noindent
Proposition~\ref{prop:gap} is the main result of this section and will be used in
Section~\ref{sec:intervals} to prove Theorem~\ref{thm:main}. The remaining
case of $\lambda(\beta)<\infty$, but $\beta$ lies at the boundary of the domain of $\lambda$,
will be treated in Section~\ref{sec:boundary} by applying a bounded perturbation to the disorder.

Our proof strategy for Proposition~\ref{prop:gap} is to compare both \(F(\beta)\) and \(F'_+(\beta)\) with the
expected full-path overlap $\E[R_N^\omega]$.
Section~\ref{sec:response} bounds the finite volume free energy derivative
$-F_N'(\beta)$ from below by the expected path overlap. 
Section~\ref{sec:freeenergy-overlap} bounds $-F_N(\beta)$ from above in terms of the
expected path overlap. Finally Section~\ref{sec:gap-proof} combines these comparisons and
passes to the infinite volume limit to prove Proposition~\ref{prop:gap}.

\Needspace{9\baselineskip}
For the rest of this section, we prove bounds that are uniform in
\(\beta\in I :=[\beta_-,\beta_+]\) for a compact interval
contained in the interior of the domain of \(\lambda\), with
\(0<\beta_-<\beta_+\). This uniformity allows us to approach a given $\beta$ 
through points where \(f\) is differentiable
(Section~\ref{sec:gap-proof}). We will denote
\begin{equation}\label{eq:interior-weights}
 Y_{\beta}(k,x):=e^{\beta\omega(k,x)-\lambda(\beta)},
 \qquad \mbox{with} \quad \E[Y_{\beta}(k,x)]=1.
\end{equation}
We omit \((k,x)\) when we just want to use  \(Y_\beta=e^{\beta\omega-\lambda(\beta)}\)
to denote a random variable with the same distribution as $Y_\beta(k, x)$.

\subsection{Bounding free energy derivative by path overlap}
\label{sec:response}

Recall the notation \(R_N^\omega\) for the full-path overlap from \eqref{eq:overlap}.
Here is the main result of this subsection.

\begin{lemma}\label{lem:response}
Let \(I=[\beta_-,\beta_+]\) be a compact interval contained in the interior
of the domain of \(\lambda\), with \(0<\beta_-<\beta_+\).
There is a constant \(c_I>0\), depending only on the disorder law and \(I\),
such that
\begin{equation}\label{eq:polymerresponse}
 -F_N'(\beta) \geq c_I\E[R_N^\omega],
 \qquad \beta\in I,\quad N\geq1.
\end{equation}
\end{lemma}
\noindent
Such a bound has been proved in various settings, but not in the generality stated here.
For standard Gaussian disorder, integration by parts gives \(-F_N'(\beta)=\beta\E[R_N^\omega]\) 
(see \cite{CarmonaHu02}), so one can just take \(c_I=\beta_-\). It has also been proved for disorder
with infinitely divisible distributions \cite[Proposition~11]{CarmonaGuerraHuMejane06}. See also
a related bound for the Brownian polymer with Poisson disorder in \cite[Lemma~7.1.2]{CometsYoshida05}
and \cite[Lemma~5.1.2]{CometsYoshida13}. 

\begin{proof}
Fix \(\beta\in I\) and let \(\mathbf{P}_N^\omega(k,x)\) be the polymer visit probability defined in 
\eqref{eq:polymer-visit-probability}.

Recall from \eqref{eq:freeenergy} that \(F_N(\beta)=f_N(\beta)-\lambda(\beta)= \frac1N\E[\log Z_{0,N}^{\beta,\omega}(0,\1)]-\lambda(\beta)\). Differentiating gives
\begin{equation}\label{eq:derivativeidentity}
 -F_N'(\beta)
 =\lambda'(\beta)-\frac1N\E\!\left[\mathbf{E}_N^\omega\!\left[\sum_{k=1}^N\omega(k,S_k)\right]\right]
 =\frac1N\sum_{k,x}\E[(\lambda'(\beta)-\omega(k,x))\mathbf{P}_N^\omega(k,x)].
\end{equation}

Next we lower bound the summand for each $(k, x)$ by conditioning on all disorder variables except \(\omega(k,x)\).
To simplify notation, we will abbreviate \(\omega:=\omega(k,x)\) and \(Y_\beta:=Y_\beta(k,x)\).
Let \(\alpha\) be the probability of the polymer visiting \((k,x)\) when
\(\omega(k,x)\) is replaced by \(0\), as in Section~\ref{sec:infinite}.
By \eqref{eq:one-site-visit-probability},
\begin{equation}\label{eq:scalarq}
 \mathbf{P}_N^\omega(k,x)
 =\frac{\alpha e^{\beta\omega}}{1-\alpha+\alpha e^{\beta\omega}}.
\end{equation}
We will prove
\begin{equation}\label{eq:lowerresponse}
 \E_{(k,x)}[(\lambda'(\beta)-\omega)\mathbf{P}_N^\omega(k,x)]
 \geq c_I\E_{(k,x)}[\mathbf{P}_N^\omega(k,x)^2],
\end{equation}
where these expectations are only w.r.t.\ \(\omega=\omega(k, x)\) and \(c_I\) is
uniform in \(\alpha\) and \(\beta\in I\). Substituting this bound into \eqref{eq:derivativeidentity}
and averaging over the other disorder then gives \eqref{eq:polymerresponse}.

We now prove the bound \eqref{eq:lowerresponse}.
If \(\alpha=0\), both sides of \eqref{eq:lowerresponse} vanish. Assume \(\alpha>0\).
Since \(\beta_+\) lies in the interior of $\lambda(\cdot)$,
\begin{equation}\label{eq:interior-moment-controls}
 \E\!\left[\sup_{\beta\in I}(1+|\omega|)Y_\beta\right]<\infty.
\end{equation}
Let \(\omega'\) be an independent copy of \(\omega\), and set
\(Y_\beta'=e^{\beta\omega'-\lambda(\beta)}\). Write
\(\mathbf{P}_N^{\omega'}(k,x)\) for the polymer visit probability with only
\(\omega(k,x)\) replaced by \(\omega'\). Then we claim that 
\begin{equation}\label{eq:twocopy}
 \E_{(k,x)}[(\lambda'(\beta)-\omega)\mathbf{P}_N^\omega(k,x)]
 =\frac12\E_{(k,x)}^{\otimes2}\!\left[
 (\omega'-\omega)(Y_\beta'-Y_\beta)
 \mathbf{P}_N^\omega(k,x)\mathbf{P}_N^{\omega'}(k,x)\right],
\end{equation}
where \(\E_{(k,x)}^{\otimes2}\) denotes expectation w.r.t.\ $\omega$ and $\omega'$
at $(k, x)$ while all other disorder are fixed. Indeed, \(\E_{(k,x)}[Y_\beta]=1\) and
\(\E_{(k,x)}[\omega Y_\beta]=\lambda'(\beta)\), so independence gives
\[
 \E_{(k,x)}[(\lambda'(\beta)-\omega)\mathbf{P}_N^\omega(k,x)]
 =\E_{(k,x)}^{\otimes2}[(\omega'-\omega)Y_\beta' \mathbf{P}_N^\omega(k,x)].
\]
Exchanging \(\omega\) and \(\omega'\) in the last expectation and averaging yields
\[
 \E_{(k,x)}[(\lambda'(\beta)-\omega)\mathbf{P}_N^\omega(k,x)]
 =\frac12\E_{(k,x)}^{\otimes2}\!\left[
 (\omega'-\omega)\bigl(Y_\beta'\mathbf{P}_N^\omega(k,x)
 -Y_\beta\mathbf{P}_N^{\omega'}(k,x)\bigr)\right].
\]
Using the definition of $\mathbf{P}_N^\omega$ from 
\eqref{eq:scalarq} and $Y_\beta=e^{\beta\omega -\lambda(\beta)}$, we obtain 
\[
 \frac{Y_\beta}{\mathbf{P}_N^\omega(k,x)}
 =e^{-\lambda(\beta)}\frac{1-\alpha+\alpha e^{\beta\omega}}{\alpha}
 =\frac{1-\alpha}{\alpha}e^{-\lambda(\beta)}+Y_\beta.
\]
\eqref{eq:twocopy} then follows by multiplying \(\mathbf{P}_N^\omega(k,x)\mathbf{P}_N^{\omega'}(k,x)\)
on both sides of the identity 
\[
\frac{Y'_\beta}{\mathbf{P}_N^{\omega'}(k,x)} - \frac{Y_\beta}{\mathbf{P}_N^\omega(k,x)} 
 = Y_\beta'-Y_\beta.
\]

To deduce \eqref{eq:lowerresponse} from  \eqref{eq:twocopy}, we first note that since \(\beta>0\), $Y_\beta$ and $\mathbf{P}_N^\omega(k,x)$ are
monotone increasing in $\omega$. In particular, the integrand in \eqref{eq:twocopy} is nonnegative.
To bound the expectation in \eqref{eq:twocopy} from below, we will restrict
$\omega'$ to a subset that depends on $\omega$. Since $\omega$ has variance
$1$ and is non-degenerate, we can choose \(a<b\) and \(M>\max\{|a|,|b|\}\) such that
\(\PP(-M\leq\omega\leq a)>0\) and \(\PP(b\leq\omega\leq M)>0\).
If \(\omega\leq(a+b)/2\), we restrict \(\omega'\) to \([b,M]\).
Then \(\omega'-\omega\geq(b-a)/2\),
\(Y_\beta'-Y_\beta\geq e^{-\lambda(\beta)}(e^{\beta b}-e^{\beta(a+b)/2})\),
and monotonicity gives \(\mathbf{P}_N^{\omega'}(k,x)\geq\mathbf{P}_N^\omega(k,x)\). Hence
\begin{equation}\label{eq:kernelbelow}
 (\omega'-\omega)(Y_\beta'-Y_\beta)\mathbf{P}_N^\omega(k,x)\mathbf{P}_N^{\omega'}(k,x)
 \geq\frac{b-a}{2}e^{-\lambda(\beta)}(e^{\beta b}-e^{\beta(a+b)/2})\mathbf{P}_N^\omega(k,x)^2.
\end{equation}

If \(\omega>(a+b)/2\), we restrict \(\omega'\) to \([-M,a]\). Even though
\(\mathbf{P}_N^{\omega'}(k,x)\leq \mathbf{P}_N^{\omega}(k,x)\) in this case, their ratio
can be bounded from below. Indeed, \eqref{eq:scalarq} gives
\[
 \frac{\mathbf{P}_N^{\omega'}(k,x)}{\mathbf{P}_N^\omega(k,x)}
 =\frac{Y_\beta'}{Y_\beta} \cdot
 \frac{1-\alpha+\alpha e^{\beta\omega}}{1-\alpha+\alpha e^{\beta\omega'}}
 \geq\frac{Y_\beta'}{Y_\beta},
\]
and hence
\[
\begin{aligned}
 (Y_\beta-Y_\beta') \mathbf{P}_N^{\omega'}(k,x) \mathbf{P}_N^\omega(k,x)
 & \geq Y_\beta'(1- Y_\beta'/Y_\beta) \mathbf{P}_N^\omega(k,x)^2 \\
 & = Y_\beta'(1-e^{-\beta(\omega-\omega')}) \mathbf{P}_N^\omega(k,x)^2.
\end{aligned}
\]
Since \(\omega-\omega'\geq(b-a)/2\) and \(Y_\beta'\geq e^{-\beta M-\lambda(\beta)}\),
we have
\begin{equation}\label{eq:kernelabove}
(\omega-\omega')(Y_\beta-Y_\beta')\mathbf{P}_N^\omega(k,x)\mathbf{P}_N^{\omega'}(k,x) \geq \frac{b-a}{2}e^{-\beta M-\lambda(\beta)}
 (1-e^{-\beta_-(b-a)/2})\mathbf{P}_N^\omega(k,x)^2.
\end{equation}
The coefficients in front of $\mathbf{P}_N^\omega(k,x)^2$ in \eqref{eq:kernelbelow} and 
\eqref{eq:kernelabove} are uniform in $\beta\in I=[\beta_-, \beta_+]$. Therefore first averaging
over \(\omega'\) on the restricted intervals, which collects a factor of either  \(\PP(b\leq\omega'\leq M)\) 
or \(\PP(-M\leq\omega'\leq a)\), and then averaging over \(\omega\) in \eqref{eq:twocopy} proves 
\eqref{eq:lowerresponse} and the lemma.
\end{proof}

\subsection{Bounding free energy by path overlap}\label{sec:freeenergy-overlap}
The next result bounds the free energy gap \(-F_N(\beta)\) in terms of the expected
full-path overlap  \(R_n^\omega\), averaged over time horizons \(n=1,\ldots,N\).

\begin{lemma}\label{lem:deletion}
Let \(I=[\beta_-,\beta_+]\) be a compact interval contained in the interior
of the domain of \(\lambda\), with \(0<\beta_-<\beta_+\).
For every \(\varepsilon>0\), there is a finite constant
\(C_{I,\varepsilon}>0\), depending only on the disorder law, \(I\), and
\(\varepsilon\), such that
\begin{equation}\label{eq:Cesaro}
 -F_N(\beta)\leq\varepsilon+
 \frac{C_{I,\varepsilon}}N\sum_{n=1}^N\E[R_n^\omega],
 \qquad \beta\in I,\quad N\geq1.
\end{equation}
\end{lemma}

\begin{remark}[Removing \(\varepsilon\) from the bound]
\label{rem:endpointcomparison}
If \(F(\beta)<0\), the additive \(\varepsilon\) in
\eqref{eq:Cesaro} can be removed by choosing 
\(\varepsilon=-F(\beta)/2\) and using the fact that
 \(F_N(\beta)\leq F(\beta)\) by superadditivity.
If \(\lambda(2\beta_+)<\infty\), \(\varepsilon\) 
can also be removed without assuming
\(F(\beta)<0\), namely
\begin{equation}\label{eq:Cesaro-no-error}
 -F_N(\beta)\leq\frac{C_I}N\sum_{n=1}^N\E[R_n^\omega],
 \qquad\beta\in I,\quad N\geq1.
\end{equation}
Assuming $\omega$ has all finite exponential moments, 
\cite[Lemma~3.1]{CometsShigaYoshida03}
(see also \cite{CarmonaHu02} for Gaussian disorder) gives a two-sided
comparison between \(-F_N(\beta)\) and the expected predictive endpoint
overlap (with disorder at the terminal time removed) averaged over time horizons. 
The proof of Lemma~\ref{lem:deletion}, see \eqref{eq:compression}
and \eqref{eq:collisioncomparison}, bounds this expected endpoint
overlap by a constant times \(\E[R_n^\omega]\), which then gives
\eqref{eq:Cesaro-no-error}. An examination of the proof of the upper bound in
\cite[Lemma~3.1]{CometsShigaYoshida03} shows that only 
second moments of \(Y_\beta\) and \(\log Y_\beta\) are needed, which
are finite if we assume \(\lambda(2\beta_+)<\infty\) and \eqref{eq:assumptions}.
\end{remark}

\begin{proof}[Proof of Lemma~\ref{lem:deletion}]
Fix \(\beta\in I\), and for simplicity, omit it from the superscript of the normalized partition
functions \(W\) defined in \eqref{eq:normalized-partition}.
We start with a classic telescopic decomposition (see e.g.~\cite[proof of Theorem~2.1]{CometsShigaYoshida03}):
\begin{equation}\label{eq:telescoping}
 -F_N(\beta)=\frac1N\sum_{n=1}^N
 \left(\E[\log W_{0,n-1}^\omega(0,\1)]
       -\E[\log W_{0,n}^\omega(0,\1)]\right).
\end{equation}
It suffices to prove that, for every time horizon \(n\geq1\),
\begin{equation}\label{eq:increment}
 \E[\log W_{0,n-1}^\omega(0,\1)]-\E[\log W_{0,n}^\omega(0,\1)]
 \leq\varepsilon+C_{I,\varepsilon}\E[R_n^\omega],
\end{equation}
since averaging this bound over \(n=1,\ldots,N\) in
\eqref{eq:telescoping} gives \eqref{eq:Cesaro}.

Under stronger moment assumptions, it is a classical result that the difference on the left-hand side of \eqref{eq:increment} is bounded by a constant times the expected polymer
endpoint overlap with the disorder at time $n$ removed, namely, set \(\omega(n,\cdot)\equiv0\) and normalize the partition function accordingly (see \cite[Lemma~3.1]{CometsShigaYoshida03}). To prove \eqref{eq:increment}, we need to control it in terms of the full-path overlap with time horizon $n$. This is accomplished by removing disorder at a fixed bulk time 
\(1\leq k \leq n-1\),  and then comparing with the case $k=n$ using a convexity argument. Another technical issue is to control the overlap at time $k$, where disorder at time $k$ has been removed, in terms of the overlap at time $k$ under the original polymer measure with time horizon $n$, which is dealt with in the proof of Lemma \ref{lem:defect} below. We now give the details.
\medskip

\emph{Step 1: Remove the disorder at time \(k\) vs at time \(n\).}
Fix a time horizon \(n\) and \(k\in\{1,\ldots,n\}\). With \(Y_\beta\) as in \eqref{eq:interior-weights}, write
\[
 W_{0,n}^{\setminus k,\omega}(0,\1)
 :=\mathbf{E}_{(0,0)}\!\left[
   \prod_{\substack{1\leq j\leq n\\j\ne k}}
   Y_{\beta}(j,S_j)\right].
\]
The superscript \(\setminus k\) denotes the removal of disorder at time $k$ and replacing the normalization
factor \(e^{-\lambda(\beta)}\) at time \(k\) by $1$. We claim that
\begin{equation}\label{eq:compression}
 \E[\log W_{0,n}^{\setminus k,\omega}(0,\1)]
 \geq\E[\log W_{0,n-1}^\omega(0,\1)].
\end{equation}
This is a specialization of the concave-order comparison in
\cite[Corollary~1]{Junk20}.
Here is the explicit comparison. Conditional on the \(k\)-th walk
increment being \(e\), with \(|e|_1=1\), we remove the \(k\)-th step from the random walk and shift the later positions by \(-e\), reindexing the disorder to preserve the values seen along the remaining path. More precisely, set
\[
 \widetilde S_j:=\begin{cases}S_j,&j<k,\\S_{j+1}-e,&j\geq k,
 \end{cases}\qquad
 \omega^{k,e}(j,x):=\begin{cases}
 \omega(j,x),&j<k,\\\omega(j+1,x+e),&j\geq k.
 \end{cases}
\]
The path \(\widetilde S\) is an \((n-1)\)-step simple random walk,
and each field \(\omega^{k,e}\) has the original i.i.d. law. Therefore
\[
 W_{0,n}^{\setminus k,\omega}(0,\1)
 =\frac1{2d}\sum_{|e|_1=1}W_{0,n-1}^{\omega^{k,e}}(0,\1).
\]
Taking expectation of the logarithm on both sides 
and applying Jensen's inequality then gives
\eqref{eq:compression}. 

Applying the bound \eqref{eq:compression}
to the left hand side of \eqref{eq:increment} and averaging over $k=1, \ldots, n$ shows that
it only remains to prove that for all $1\leq k\leq n$, 
\begin{equation}\label{eq:316}
 \E[\log W_{0,n}^{\setminus k,\omega}(0,\1)]
       -\E[\log W_{0,n}^\omega(0,\1)]
 \leq \varepsilon+C_{I,\varepsilon}
                   \E\left[\sum_x \mathbf{P}_n^\omega(k,x)^2\right],
\end{equation}
since $\E[R_n^\omega] = \frac{1}{n} \E\big[\sum_{k, x}\mathbf{P}_n^\omega(k,x)^2\big]$.

\emph{Step 2: Bound in terms of the overlap.} The difference on the left hand side of \eqref{eq:316}
can be expressed in terms of \(\pi_x\), the probability that \(S_k=x\) under the polymer measure
with the disorder at time \(k\) removed, namely,
\begin{equation}\label{eq:omitted-time-weights}
 \pi_x:=
 \frac{\mathbf{E}_{(0,0)}[\1_{\{S_k=x\}}
         \prod_{\substack{1\leq j\leq n\\j\ne k}}
                    Y_\beta(j,S_j)]}
      {W_{0,n}^{\setminus k,\omega}(0,\1)}.
\end{equation}
This probability vector depends only on the disorder at times other than \(k\). 
We have
\[
 \frac{W_{0,n}^\omega(0,\1)}{W_{0,n}^{\setminus k,\omega}(0,\1)}
 =\sum_x\pi_xY_\beta(k,x)\qquad \mbox{and} \quad 
 \mathbf{P}_n^\omega(k,x)=
 \frac{\pi_xY_\beta(k,x)}
      {\sum_y\pi_yY_\beta(k,y)}.
\]
Applying Lemma~\ref{lem:defect} below with the probability vector \((\pi_x)_{x\in \Z^d}\) 
and the independent variables \(Y_\beta(k,x)\) then gives \eqref{eq:316}, and hence
\eqref{eq:increment}.
\end{proof}
\medskip

It remains to prove the following lemma.
\begin{lemma}\label{lem:defect}
For every \(\varepsilon>0\), there is a finite \(C_{I,\varepsilon}>0\)
such that the following holds. Let \((\pi_i)\) be a probability
vector on a finite or countable index set, let \((Y_{\beta,i})\) be independent copies of \(Y_{\beta}=e^{\beta\omega-\lambda(\beta)}\), and set
\[
 Z:=\sum_i\pi_iY_{\beta,i}.
\]
Then, uniformly over \(\beta\in I\) and the probability vector $\pi$,
\begin{equation}\label{eq:defect}
 0\leq-\E[\log Z]\leq\varepsilon+
 C_{I,\varepsilon}\E\!\left[\sum_i
                   \left(\frac{\pi_iY_{\beta,i}}Z\right)^2\right].
\end{equation}
\end{lemma}
\noindent
Similar bounds have appeared in \cite[Lemma~3.1]{CometsShigaYoshida03}, which makes a stronger moment
assumption on $Y_\beta$, and gives a bound of the form $-\E[\log Z]\leq C\sum_i\pi_i^2$. 
Comparing \(\pi_i\) with \(\pi_iY_{\beta,i}/Z\) as in \eqref{eq:collisioncomparison} would give \eqref{eq:defect} 
without \(\varepsilon\).  Here the additive \(\varepsilon\) allows us to replace the stronger moment assumption on $Y_\beta$ by uniform integrability of $(Y_\beta)_{\beta\in I}$.
We will need \eqref{eq:defect} in this form in Section~\ref{sec:boundary}, where we prove Theorem \ref{thm:main} for the case \(\lambda(\beta)<\infty\) but \(\lambda(\beta')=\infty\) for every \(\beta'>\beta\).

\begin{proof}
Note that \(\E[Z]=1\) and \(0<Z<\infty\) almost surely. Concavity of \(\log\) gives
\(\E[\log Z]\leq\log\E[Z]=0\).

Write \(\|\pi\|_2^2:=\sum_i\pi_i^2\). For the upper bound in \eqref{eq:defect},  we first prove
\(-\E[\log Z]\leq\varepsilon+C_{I,\varepsilon}\|\pi\|_2^2\), and then bound
\(\|\pi\|_2^2\) by a multiple of $\E[\sum_i (\pi_iY_{\beta,i}/Z)^2]$, which in the proof of Lemma~\ref{lem:deletion}, corresponds to the overlap at a given time w.r.t.\ the original polymer measure. 

\emph{Step 1: Bound \(-\E[\log Z]\) using \(\|\pi\|_2^2\).}
Write \(\log^\pm z:=\max\{\pm\log z,0\}\). Then
\[
 -\E[\log Z]=\E[\log^-Z]-\E[\log^+Z]\leq\E[\log^-Z].
\]
Since \(\log^-Z\leq\varepsilon/2\) on \(\{Z\geq e^{-\varepsilon/2}\}\),
it remains to control its expectation on \(\{Z<e^{-\varepsilon/2}\}\).
To control \(\E[\log^-Z\,\1_{\{Z<e^{-\varepsilon/2}\}}]\) by
Cauchy--Schwarz, we first bound
\(\E[(\log^-Z)^2]\) uniformly in \(\beta\) and \(\pi\).
Since \(\log^-Y_\beta\leq\beta_+|\omega|+\sup_{\beta\in I}|\lambda(\beta)|\),
assumption \eqref{eq:assumptions} gives
\begin{equation}\label{eq:negative-log-moment}
 K_I:=\sup_{\beta\in I}
 \bigl(\E[(\log^-Y_\beta)^2]\bigr)^{1/2}<\infty.
\end{equation}
Applying Jensen's inequality to the convex function \(z\mapsto(\log^-z)^2\) w.r.t.\ the probability vector 
$\pi$ gives 
\[
 \E[(\log^-Z)^2]\leq
 \E\!\left[\sum_i\pi_i(\log^-Y_{\beta,i})^2\right]\leq K_I^2.
\]
Cauchy--Schwarz and the preceding bound then give
\begin{equation}\label{eq:320}
 \E[\log^-Z\,\1_{\{Z<e^{-\varepsilon/2}\}}]
 \leq \bigl(\E[(\log^-Z)^2]\bigr)^{1/2}
       \sqrt{\PP(Z<e^{-\varepsilon/2})}
 \leq K_I\sqrt{\PP(Z<e^{-\varepsilon/2})}.
\end{equation}
If $Y_{\beta, i}$ is bounded, then we can control the deviation of $Z=\sum \pi_i Y_{\beta, i}$ from its mean $1$ by Chebyshev's inequality, when $\|\pi\|_2^2$ is small. Here we use the uniform integrability of \((Y_\beta)_{\beta\in I}\) 
(by \eqref{eq:interior-moment-controls}) to choose a truncation level \(L_\varepsilon\geq1\) such that
\[
 \sup_{\beta\in I}\E[(Y_\beta-L_\varepsilon)^+]
 \leq\frac{1-e^{-\varepsilon/2}}2.
\]
Denote \(V:=\sum_i\pi_i(Y_{\beta,i}\wedge L_\varepsilon)\).
The choice of \(L_\varepsilon\), the fact that $\E[Y_{\beta, i}]=1$, and independence give
\[
 \begin{gathered}
 \E[V]\geq\frac{1+e^{-\varepsilon/2}}2,\\
 \Var(V)=\sum_i\pi_i^2\Var(Y_{\beta,i}\wedge L_\varepsilon)
 \leq\sum_i\pi_i^2\E[(Y_{\beta,i}\wedge L_\varepsilon)^2]
 \leq L_\varepsilon\|\pi\|_2^2.
 \end{gathered}
\]
Since \(Z\geq V\), applying Chebyshev's inequality to $V- \E[V]$ then gives
\begin{equation}\label{eq:lowertailZ}
 \PP(Z<e^{-\varepsilon/2}) \leq \PP(V<e^{-\varepsilon/2})
 \leq \PP\left(V-\E[V] <\frac{e^{-\varepsilon/2}-1}{2}\right)
 \leq\frac{4L_\varepsilon\|\pi\|_2^2}{(1-e^{-\varepsilon/2})^2}.
\end{equation}
Substituting into \eqref{eq:320} then gives 
\begin{equation}\label{eq:defectS}
 \begin{aligned}
 -\E[\log Z]&\leq\frac\varepsilon2
 +K_I\sqrt{\PP(Z<e^{-\varepsilon/2})}
 \leq\frac\varepsilon2+
 \frac{2K_I\sqrt{L_\varepsilon}}{1-e^{-\varepsilon/2}}\|\pi\|_2
 \leq\varepsilon+C_{I,\varepsilon}\|\pi\|_2^2,
 \end{aligned}
\end{equation}
where the last inequality uses the elementary bound
\(a x\leq\varepsilon/2+a^2x^2/(2\varepsilon)\).

\emph{Step 2: Comparing overlaps.}
First note that by Cauchy--Schwarz and \eqref{eq:negative-log-moment},
\[
 \E[\log Y_\beta]\geq-\E[\log^-Y_\beta]
 \geq-\bigl(\E[(\log^-Y_\beta)^2]\bigr)^{1/2}\geq-K_I.
\]
For each \(\pi_i>0\), Jensen's inequality for the exponential function gives
\[
 \begin{aligned}
 \E\!\left[\left(\frac{\pi_iY_{\beta,i}}Z\right)^2\right]
 &=\pi_i^2\E\!\left[e^{2(\log Y_{\beta,i}-\log Z)}\right]\\
 &\geq\pi_i^2e^{2\E[\log Y_\beta]-2\E[\log Z]}
 \geq e^{-2K_I}\pi_i^2,
 \end{aligned}
\]
where the last inequality also uses \(\E[\log Z]\leq0\).
Summing over \(i\) then gives
\begin{equation}\label{eq:collisioncomparison}
\|\pi\|_2^2 \leq e^{2K_I} \E\!\left[\sum_i\left(\frac{\pi_iY_{\beta,i}}Z\right)^2\right].
\end{equation}
Combining \eqref{eq:defectS} and \eqref{eq:collisioncomparison} proves
\eqref{eq:defect} after enlarging \(C_{I,\varepsilon}\).
\end{proof}

\subsection{Strict gap between the free energy derivatives}\label{sec:gap-proof}
Combining Lemmas~\ref{lem:response} and~\ref{lem:deletion}, we now deduce that
strictly negative free energy forces a strictly negative right derivative.
Recall that $F_N(\beta)=f_N(\beta) -\lambda(\beta)$, and
\(F'_+(\beta)=f'_+(\beta)-\lambda'(\beta)\) denotes
the right derivative of \(F\). By \eqref{eq:raw-freeenergy}, \(f\) is
the finite pointwise limit of the convex functions \(f_N\). It is
therefore convex, and \(F=f-\lambda\) is continuous on \(I\).

\begin{proof}[Proof of Proposition~\ref{prop:gap}]
Fix \(\varepsilon>0\). Combining Lemmas~\ref{lem:response}
and~\ref{lem:deletion} gives
\begin{equation}\label{eq:324}
 -F_N(\beta)\leq\varepsilon -
 \frac{C_{I,\varepsilon}}{c_I N}\sum_{n=1}^N F_n'(\beta).
\end{equation}
Suppose that \(f\) is differentiable at \(\beta\in I\).
Convexity of $f_N$ gives
\begin{equation}\label{eq:convex-secants}
 \frac{f_N(\beta)-f_N(\beta-v)}v\leq f_N'(\beta)
 \leq\frac{f_N(\beta+v)-f_N(\beta)}v.
\end{equation}
First let \(N\to\infty\) and use the pointwise convergence of \(f_N\to f\), and then let
\(v\downarrow0\). The upper and lower bounds both tend to \(f'(\beta)\), hence
\(f_N'(\beta)\to f'(\beta)\) and 
\[
 -F_n'(\beta)\longrightarrow-F'(\beta)
 =\lambda'(\beta)-f'(\beta)\geq0.
\]
Therefore \(N^{-1}\sum_{n=1}^N F_n'(\beta)\) also converges to \(F'(\beta)\), and thus we deduce from 
\eqref{eq:324}
\begin{equation}\label{eq:gapbound}
 -F(\beta)\leq\varepsilon -
 \frac{C_{I,\varepsilon}}{c_I} F'(\beta).
\end{equation}

Finally, for any \(\beta\) in the interior of the domain of $\lambda(\cdot)$ 
with \(F(\beta)<0\), set \(\varepsilon=-F(\beta)/2>0\) and apply  \eqref{eq:gapbound} 
at a sequence of $\beta_n\downarrow \beta$ that are points
of differentiability of $F$. This gives 
$$
 - F(\beta_n) + \frac{1}{2} F(\beta) \leq - \frac{C_{I,\varepsilon}}{c_I} F'(\beta_n).
$$
Sending $n\to\infty$ and using the fact that $F(\beta_n)\to F(\beta)$ and $F'(\beta_n) \to F'_+(\beta)$ then gives
$$
-F_+'(\beta) \geq - \frac{c_I} {2C_{I,\varepsilon}} F(\beta) >0.
$$
This concludes the proof of Proposition~\ref{prop:gap}.
\end{proof}

\begin{remark}[Junk's argument] \label{rem:junk-temperature}
For bounded disorder, Proposition~\ref{prop:gap} can be deduced from
Junk's results in \cite{Junk20, Junk23}, which we sketch here.
With \(Y_\beta\) as in \eqref{eq:interior-weights}, we use the following two inequalities.
\begin{enumerate}
\item[(i)] For each compact interval \(I\subset(0,\infty)\), there exists \(c>0\) 
depending only on the disorder law and \(I\), such that for sufficiently
close \(\beta<\beta'\in I\) and
\(\rho:=1-c(\beta'-\beta)\in(0,1)\),
\[
 NF_N(\beta)\geq
 \E\!\left[\log \mathbf{E}_{(0,0)}\!\left[
 \prod_{j=1}^N\bigl(1-\rho+\rho Y_{\beta'}(j,S_j)\bigr)
 \right]\right],\qquad N\geq1.
\]
This inequality can be obtained by applying
\cite[Theorem~2.6]{Junk23} to the convex function \(x\mapsto-\log x\).

\item[(ii)] Fix times \(1\leq n_1<\cdots<n_k\leq N\)
and retain the disorder only at these times. Then
\[
 \E\!\left[\log\mathbf{E}_{(0,0)}\!\left[
 \prod_{j=1}^kY_{\beta'}(n_j,S_{n_j})\right]\right]
 \geq kF_k(\beta').
\]
This follows from \cite[Corollary~2]{Junk20}.
\end{enumerate}
Expand the product in (i), interpret $\rho$ and $1-\rho$ as probabilities of 
choosing either $Y_{\beta'}(j,S_j)$ or $1$ for each factor in the expansion, and interchange this
expectation with the log by Jensen's inequality then allows us to apply (ii) to each term in
the resulting sum. By law of large numbers for sums of i.i.d.\ Bernoulli random 
variables with parameter $\rho$, most contributions come from terms with $k=(1+o(1))\rho N$ in (ii),
which leads to
\begin{equation}\label{eq:junk-temperature-comparison}
 F(\beta)\geq\rho F(\beta')
 =\bigl(1-c(\beta'-\beta)\bigr)F(\beta').
\end{equation}
Rearranging and letting \(\beta'\downarrow\beta\) then yields
\begin{equation}\label{eq:junk-derivative}
 F'_+(\beta)\leq cF(\beta)<0
 \quad\text{if } F(\beta)<0.
\end{equation}
\end{remark}

\section{Proof of Theorem~\ref{thm:main} for finite annealed free energy}\label{sec:intervals}

In this section, we prove Theorem~\ref{thm:main} for the case $\lambda(\beta)<\infty$.
We first treat the case that \(\beta\) lies in the interior of the domain of \(\lambda\).
The statement that the full-path overlap $R_N^\omega$ vanishes when \(F(\beta)=0\) follows directly from
Lemma~\ref{lem:response}. Using the strict gap between the free energy derivatives
established in Section~\ref{sec:perturbation}, we make the heuristic in
Section~\ref{sec:proof-ideas} rigorous and prove that the overlap is bounded away
from zero with high probability in the strong disorder regime.
In Section~\ref{sec:interval-averages}, we obtain the free energy estimates needed
to control the average disorder along a polymer path on a prescribed macroscopic
time interval. Section~\ref{sec:direct-conditional} combines these estimates with the
free energy derivative gap to bound the probability of small conditional overlap,
and Section~\ref{sec:finite-mean-overlap} then deduces the overlap bound
simultaneously on all macroscopic intervals.
The case when $\beta$ lies at the boundary of the domain of $\lambda(\cdot)$ will be treated in
Section~\ref{sec:boundary}, which requires adaptation of arguments in Section~\ref{sec:perturbation} by applying
a bounded perturbation to the disorder.

\subsection{Vanishing overlap when the free energy is zero}\label{sec:vanishing-overlap}

\begin{proof}[Proof of Theorem~\ref{thm:main}(2) at interior temperatures]
If \(F(\beta)=0\), the convex function \(f\) touches its smooth upper bound \(\lambda\) at \(\beta\).
Hence
\[
 \lambda'(\beta)\leq f'_-(\beta)\leq f'_+(\beta)\leq\lambda'(\beta),
\]
so \(f\) is differentiable at \(\beta\) with \(f'(\beta)=\lambda'(\beta)\).
The convexity bounds in \eqref{eq:convex-secants}
give \(f_N'(\beta)\to\lambda'(\beta)\).
Lemma~\ref{lem:response} then gives
\[
 0\leq c\E[R_N^\omega]
 \leq\lambda'(\beta)-f_N'(\beta)\longrightarrow0
\]
for some \(c>0\).
\end{proof}

\subsection{Free energy and average disorder on macroscopic time intervals}\label{sec:interval-averages}

We establish two ingredients for controlling the average disorder along a
sampled polymer path. Lemma~\ref{lem:interval-freeenergy} shows that changing
the inverse temperature on a macroscopic time interval produces the same limiting
free energy change per unit time as changing it along the whole polymer.
This holds even though the polymer's positions at the beginning and end of
that time interval are random and their joint distribution can depend on
the disorder outside the interval. Lemma~\ref{lem:path-disorder} controls the average disorder seen along the polymer
on such time intervals, and establishes concentration around \(f'(\beta)\) when \(f\)
is differentiable at \(\beta\). These estimates will be used in
Section~\ref{sec:direct-conditional}.

We change the
inverse temperature from \(\beta\) to \(\beta+t\) only on a macroscopic time interval, 
where \(\beta+t>0\) also lies in the interior of the domain of \(\lambda\). This 
allows us to detect the average disorder seen along a typical polymer path on that
time interval, just as $f'(\beta)$ gives the average disorder seen along a polymer
path on the full time interval (Lemma~\ref{lem:path-disorder}).

For a nonempty interval \(I\subseteq\{1,\ldots,N\}\), define
\begin{equation}\label{eq:interval-partition}
 Z_{0,N;I}^{\omega,t}(0,\1):=\mathbf{E}_{(0,0)}\!\left[\exp\left\{
 \beta\sum_{k=1}^N\omega(k,S_k)
       +t\sum_{k\in I}\omega(k,S_k)\right\}\right],
\end{equation}
where we omitted $\beta$ from the superscript. In particular, \(Z_{0,N;I}^{\omega,0}(0,\1)=Z_{0,N}^\omega(0,\1)\).

For Gaussian disorder, \cite[Theorem~4.1 and Proposition~5.1]{Bates21}
give free energy limits with different inverse temperatures on different time intervals.
The following lemma gives \(L^1(\PP)\) convergence for general disorder
satisfying \eqref{eq:assumptions}, uniformly over macroscopic intervals.

\begin{lemma}\label{lem:interval-freeenergy}
For each fixed \(t\) with \(\beta+t>0\) in the interior of the domain
of \(\lambda\), and each \(\eta_0\in(0,1]\),
\begin{equation}\label{eq:interval-freeenergy}
 \sup_{\substack{\text{interval} \ I\subseteq\{1,\ldots,N\}\\
                  |I|\geq\eta_0N}}
 \E\!\left[\left|\frac1{|I|}\log\frac{Z_{0,N;I}^{\omega,t}(0,\1)}{Z_{0,N}^\omega(0,\1)}
               -[f(\beta+t)-f(\beta)]\right|\right]\xrightarrow[N\to\infty]{}0.
\end{equation}
\end{lemma}

\begin{proof}
Following Bates~\cite[Sections~4--5]{Bates21}, we compare the two partition
functions by splitting the time interval at integers \(0\leq r<s\leq N\)
such that \(I=(r,s]\cap\Z\). The logarithm in \eqref{eq:interval-freeenergy}
then decomposes as
\begin{equation}\label{eq:interval-log-decomposition}
 \log\frac{Z_{0,N;I}^{\omega,t}(0,\1)}{Z_{0,N}^\omega(0,\1)}
 =\log\frac{Z_{0,s;I}^{\omega,t}(0,\1)}{Z_{0,r}^\omega(0,\1)}
  -\log\frac{Z_{0,s}^\omega(0,\1)}{Z_{0,r}^\omega(0,\1)}
  +\log\frac{Z_{0,N;I}^{\omega,t}(0,\1)}{Z_{0,s;I}^{\omega,t}(0,\1)}
  -\log\frac{Z_{0,N}^\omega(0,\1)}{Z_{0,s}^\omega(0,\1)}.
\end{equation}
After division by \(|I|\), we will show that the first two terms converge to \(f(\beta+t)\)
and \(-f(\beta)\), respectively. The last two log ratios, divided by \(|I|\),
have the same approximation \(\E[\log Z_{s,N}^\omega(0,\1)]/|I|\), so their
difference tends to zero. We will show
these estimates hold in \(L^1(\PP)\) uniformly for \(|I|\geq\eta_0N\).

For the first ratio in \eqref{eq:interval-log-decomposition}, the Markov
property at time \(r\) gives
\begin{equation}\label{eq:4.3}
 \begin{aligned}
 \frac{Z_{0,s;I}^{\omega,t}(0,\1)}{Z_{0,r}^\omega(0,\1)}
 =\sum_x\frac{Z_{0,r}^\omega(0,x)}{Z_{0,r}^\omega(0,\1)}
      Z_{r,s}^{\beta+t,\omega}(x,\1) =\mathbf{E}_r^\omega\!\left[Z_{r,s}^{\beta+t,\omega}(S_r,\1)\right],
 \end{aligned}
\end{equation}
where \(\mathbf{E}_r^\omega\) is expectation under the polymer measure
with time horizon \(r\) at inverse temperature \(\beta\).
Given \(\omega\), the expectation in \eqref{eq:4.3} averages
\(Z_{r,s}^{\beta+t,\omega}(x,\1)\) over the possible values \(x\) of
\(S_r\). Since \(S_r\) lies in \(\Lambda_N:=[-N,N]^d\cap\Z^d\), the
log ratio lies between the minimum and maximum of
\(\log Z_{r,s}^{\beta+t,\omega}(x,\1)\) over \(x\in\Lambda_N\).
By translation invariance, for every \(x\in\Z^d\),
\[
 \E[\log Z_{r,s}^{\beta+t,\omega}(x,\1)]=|I|f_{|I|}(\beta+t).
\]
We can then bound 
\begin{align}
 \E\!\left[\left|\log\frac{Z_{0,s;I}^{\omega,t}(0,\1)}{Z_{0,r}^\omega(0,\1)}
                    -|I|f_{|I|}(\beta+t)\right|\right]
 & \leq \E\!\left[\max_{x\in \Lambda_N}
           \left|\log Z_{r,s}^{\beta+t,\omega}(x,\1)
             -\E[\log Z_{r,s}^{\beta+t,\omega}(x,\1)]\right|\right] \nonumber \\
 & \leq C\sqrt{N\log(N+1)},\label{eq:interval-segment-maximum}
 \end{align}
where the last inequality is a concentration estimate that will be proved below. 

Exactly the same argument can be applied to \(Z_{0,N;I}^{\omega,t}(0,\1)/Z_{0,s;I}^{\omega,t}(0,\1)\),
which is the expectation of \(Z_{s,N}^\omega(S_s,\1)\) under the polymer measure
with time horizon \(s\), inverse temperature \(\beta+t\) on \(I\) and
\(\beta\) before \(I\). This leads to the same bound as in \eqref{eq:interval-segment-maximum},
\begin{equation}\label{eq:interval-final-ratio}
 \E\!\left[\left|
 \log\frac{Z_{0,N;I}^{\omega,t}(0,\1)}{Z_{0,s;I}^{\omega,t}(0,\1)}
       - (N-s) f_{N-s}(\beta) \right|\right]
 \leq C\sqrt{N\log(N+1)}.
\end{equation}

In \eqref{eq:interval-log-decomposition}, apply \eqref{eq:interval-segment-maximum}
to the first two log ratios and \eqref{eq:interval-final-ratio} to the last two,
setting \(t=0\) for the second and fourth ratios. The triangle inequality
then gives
\begin{equation}\label{eq:interval-ratio-L1}
 \E\!\left[\left|
 \log\frac{Z_{0,N;I}^{\omega,t}(0,\1)}{Z_{0,N}^\omega(0,\1)}
       -|I|[f_{|I|}(\beta+t)-f_{|I|}(\beta)]\right|\right]
 \leq C\sqrt{N\log(N+1)}.
\end{equation}
This estimate is uniform
over \(I\), and division by \(|I|\geq\eta_0N\) makes its right side
tend to zero as $N\to\infty$. Finally, \eqref{eq:raw-freeenergy} gives
\(f_{|I|}(\beta+t)-f_{|I|}(\beta)\to f(\beta+t)-f(\beta)\), uniformly for
\(|I|\geq\eta_0N\). Thus \eqref{eq:interval-ratio-L1} implies \eqref{eq:interval-freeenergy}.

It only remains to prove the concentration estimate in \eqref{eq:interval-segment-maximum}
with \(C\) depending only on the disorder law, \(d,\beta,t\).
We first bound the exponential moments of the centered log partition
function for a given starting site by adapting the martingale argument of
Liu and Watbled~\cite[(6.9) and proof of Lemma~6.4]{LiuWatbled09}.
We cannot apply their result directly because at inverse temperature \(\beta+t\), 
their Theorem~6.1 requires \(\E[e^{(\beta+t)|\omega|}]<\infty\), which may not be 
satisfied under our assumption \eqref{eq:assumptions} since \(\E[e^{-(\beta+t)\omega}]\) 
could be infinite.

Let \(\mathcal F_j:=\sigma(\omega(k,x):1\leq k\leq j,\ x\in\Z^d)\).
For \(1\leq j\leq n\), define the martingale difference
\[
 D_j:=\E[\log Z_{0,n}^{\beta+t,\omega}(0,\1)\mid\mathcal F_j]
       -\E[\log Z_{0,n}^{\beta+t,\omega}(0,\1)\mid\mathcal F_{j-1}],
\]
so that $\log Z_{0,n}^{\beta+t,\omega}(0,\1)-nf_n(\beta+t)=\sum_{j=1}^n D_j$.
With \(\pi_x\) as in \eqref{eq:omitted-time-weights} at inverse temperature
\(\beta+t\) and with \(k=j\), write
\[
 B_j:=\frac{W_{0,n}^{\beta+t,\omega}(0,\1)}
             {W_{0,n}^{\beta+t,\setminus j,\omega}(0,\1)}
     =\sum_x\pi_xY_{\beta+t}(j,x).
\]
The denominator depends only on the disorder outside time \(j\), so we have
\[
 D_j=\E[\log B_j\mid\mathcal F_j]-\E[\log B_j\mid\mathcal F_{j-1}].
\]

Let \(a>0\) be as in \eqref{eq:assumptions}.  At inverse temperature \(\beta+t\),
choose \(0<\rho\leq1\) such that \(\rho(\beta+t)\leq a\).
Applying Jensen's inequality twice, we have
\[
 \begin{aligned}
 \E[e^{\pm\rho D_j}\mid\mathcal F_{j-1}]
 &=e^{\mp\rho\E[\log B_j\mid\mathcal F_{j-1}]}
   \E\!\left[e^{\pm\rho\E[\log B_j\mid\mathcal F_j]}\mid\mathcal F_{j-1}\right]\\
 &\leq \E[B_j^{\mp\rho}\mid\mathcal F_{j-1}]
       \E\!\left[\E[B_j^{\pm\rho}\mid\mathcal F_j]\mid\mathcal F_{j-1}\right]\\
 &=\E[B_j^{\mp\rho}\mid\mathcal F_{j-1}]
   \E[B_j^{\pm\rho}\mid\mathcal F_{j-1}].
 \end{aligned}
\]
Since \(e^{\rho|D_j|}\leq e^{\rho D_j}+e^{-\rho D_j}\),
adding the two bounds gives
\begin{equation}\label{eq:interval-martingale-moments}
 \E[e^{\rho|D_j|}\mid\mathcal F_{j-1}]
 \leq 2\E[B_j^\rho\mid\mathcal F_{j-1}]\E[B_j^{-\rho}\mid\mathcal F_{j-1}]
 \leq K_t:=2\E[Y_{\beta+t}^{-\rho}]<\infty,
\end{equation}
where the second inequality follows from the bounds (by Jensen)
\[
 \E[B_j^\rho\mid\mathcal F_{j-1}]
 \leq \bigl(\E[B_j\mid\mathcal F_{j-1}]\bigr)^\rho=1,\qquad
 \E[B_j^{-\rho}\mid\mathcal F_{j-1}]\leq\E[Y_{\beta+t}^{-\rho}]<\infty,
\]
and the finiteness of $\E[Y_{\beta+t}^{-\rho}]$ follows from 
\eqref{eq:assumptions} and \(\rho(\beta+t)\leq a\).

Applying the martingale exponential inequality in
Watbled~\cite[Theorem~2.1]{Watbled12} to \(\rho D_j\) then
gives that, for every integer \(v\geq0\), \(x\in\Z^d\), \(n\geq0\), and \(|u|\leq\rho\),
\begin{equation}\label{eq:interval-layer-concentration}
 \E\!\left[e^{u[\log Z_{v,v+n}^{\beta+t,\omega}(x,\1)
       -\E[\log Z_{v,v+n}^{\beta+t,\omega}(x,\1)]]}\right]
 \leq\exp\{K_tnu^2/\rho^2\}.
\end{equation}
Write \(Z_x:=\log Z_{v,v+n}^{\beta+t,\omega}(x,\1)
       -\E[\log Z_{v,v+n}^{\beta+t,\omega}(x,\1)]\).
For \(0\leq n\leq N\) and \(0<u\leq\rho\), we use the bound 
\(e^{u\max_{x\in \Lambda_N}|Z_x|}\leq\sum_{x\in \Lambda_N}(e^{uZ_x}+e^{-uZ_x})\)
and \eqref{eq:interval-layer-concentration} to obtain
\[
 \begin{aligned}
 \E\!\left[\max_{x\in \Lambda_N}|Z_x|\right] \leq \frac{1}{u}\log \E\!\left[e^{u\max_{x\in \Lambda_N}|Z_x|}\right]
 &\leq \frac{1}{u}\log\sum_{x\in \Lambda_N}
       \left(\E[e^{uZ_x}]+\E[e^{-uZ_x}]\right)\\
 &\leq \frac{\log(2|\Lambda_N|)}{u}+\frac{K_tNu}{\rho^2}.
 \end{aligned}
\]
Since \(|\Lambda_N|=(2N+1)^d\), taking \(u=\rho\sqrt{\log(N+1)/N}\) gives
the last inequality in \eqref{eq:interval-segment-maximum}.
\end{proof}

\medskip
The next lemma relates the average disorder along a polymer path on a
macroscopic interval to the derivative of the quenched free energy \(f\).
Its proof combines Lemma~\ref{lem:interval-freeenergy} with an exponential
moment argument for Gibbs measures (see e.g.\ the G\"artner--Ellis upper bound
\cite[proof of Theorem~2.3.6(a)]{DemboZeitouni10} and
\cite[Theorem~1 and Remark~3]{AuffingerChen17}).

\begin{lemma}\label{lem:path-disorder}
Assume \eqref{eq:assumptions}, and let \(\beta>0\) lie in the interior of the
domain of \(\lambda\). For every fixed \(\eta_0\in(0,1]\) and \(\varepsilon>0\),
\begin{equation}\label{eq:path-disorder-upper}
 \sup_{{\rm interval}\, |I|\geq\eta_0N}
 \E\!\left[\mathbf{E}_N^\omega\!\left[
 \left(\frac1{|I|}\sum_{k\in I}\omega(k,S_k)-f'_+(\beta)-\varepsilon\right)^+\,
 \right]\right]\xrightarrow[N\to\infty]{}0,
\end{equation}
where \(f'_+\) denotes the right derivative of \(f\).
If \(f\) is differentiable at \(\beta\), then also
\begin{equation}\label{eq:path-disorder-concentration}
 \sup_{{\rm interval}\, |I|\geq\eta_0N}
 \E\!\left[\mathbf{P}_N^\omega\!\left(
 \left|\frac1{|I|}\sum_{k\in I}\omega(k,S_k)-f'(\beta)\right|>\varepsilon
 \right)\right]\xrightarrow[N\to\infty]{}0.
\end{equation}
\end{lemma}

\begin{proof}
For \(\beta+t>0\), the definition of the Gibbs measure \eqref{eq:gibbs} gives
\begin{equation}\label{eq:path-disorder-mgf}
 \mathbf{E}_N^\omega\!\left[e^{t\sum_{k\in I}\omega(k,S_k)}\right]
 =\frac{Z_{0,N;I}^{\omega,t}(0,\1)}{Z_{0,N}^\omega(0,\1)}.
\end{equation}
Choose \(t>0\) small so that \(\beta+t\) lies in the interior of the
domain of \(\lambda\) and
$$
\frac{1}{t}\big( f(\beta+t)-f(\beta)\big)<f'_+(\beta)+\varepsilon.
$$
Using \(z^+=\frac{1}{t|I|} \max\{t|I| z, 0\} \leq \frac{1}{t|I|}  \log(1+e^{t|I|z})\), Jensen's inequality and
\eqref{eq:path-disorder-mgf}, we obtain
\[
 \begin{aligned}
 \mathbf{E}_N^\omega\!\left[
 \left(\frac1{|I|}\sum_{k\in I}\omega(k,S_k)-f'_+(\beta)-\varepsilon\right)^+\,
 \right]
 \leq & \frac1{t|I|}\log\left(1+e^{-t|I|(f'_+(\beta)+\varepsilon)}
                  \frac{Z_{0,N;I}^{\omega,t}(0,\1)}{Z_{0,N}^\omega(0,\1)}\right)\\
 \leq & \left(\frac1{t|I|}\log
                  \frac{Z_{0,N;I}^{\omega,t}(0,\1)}{Z_{0,N}^\omega(0,\1)}
                  -f'_+(\beta)-\varepsilon\right)^+
       +\frac{\log2}{t|I|},
 \end{aligned}
\]
where in the last inequality, we used the bound $\log(1+e^u)\leq u^++\log2$.
By Lemma~\ref{lem:interval-freeenergy}, the quantity inside the positive
part converges in \(L^1(\PP)\) to
\([f(\beta+t)-f(\beta)]/t-f'_+(\beta)-\varepsilon<0\), uniformly over
\(|I|\geq\eta_0N\). Taking expectations then gives
\eqref{eq:path-disorder-upper}.

If \(f\) is differentiable at \(\beta\), we can apply the exponential Markov
inequality with \(t>0\) and \(t<0\) to bound the probability that the average
disorder deviates from \(f'(\beta)\) by more than \(\varepsilon\).
The rest of the proof is the same, using Lemma~\ref{lem:interval-freeenergy}.
\end{proof}

\subsection{Conditional overlap on a macroscopic interval}\label{sec:direct-conditional}

Recall the conditional overlap \(r_{N,I}^\omega(S)\) from
\eqref{eq:conditional-overlap}. The main result of this section is
Proposition~\ref{prop:direct-conditional-overlap}, which gives a polynomial
bound on the probability that a sampled polymer path has small conditional
overlap on a prescribed macroscopic time interval. This is an extension of
\cite[Theorem~1.4]{BatesChatterjee20}, which proves a qualitative bound 
for Gaussian disorder using Gaussian perturbations. We will employ a different 
proof strategy. 

\begin{proposition}\label{prop:direct-conditional-overlap}
Assume \eqref{eq:assumptions}. Let \(\beta>0\) lie in the interior of the
domain of \(\lambda\), and suppose \(F(\beta)<0\). There exist \(a\in(0,1)\)
and \(C<\infty\), depending only on \(d,\beta\) and the disorder law, such that
for every fixed \(\eta_0,\delta\in(0,1]\),
\begin{equation}\label{eq:direct-conditional-tail}
 \limsup_{N\to\infty}\sup_{|I|\geq\eta_0N}
 \E\bigl[\mathbf{P}_N^\omega(r_{N,I}^\omega(S)\leq\delta)\bigr]
 \leq C\delta^a,
\end{equation}
where the supremum is over intervals \(I\subseteq\{1,\ldots,N\}\).
\end{proposition}

We briefly recall the heuristic. 
By \eqref{eq:conditional-overlap}, small conditional overlap \(r_{N,I}^\omega(S)\) 
means that most polymer visit probabilities $\mathbf{P}_N^\omega(k,S_k)$
along the path $S$ are small. The approximate
exponential tilting explained after \eqref{eq:one-site-conditional-law}
suggests that such paths see an average disorder close to \(\lambda'(\beta)\).
On the other hand, Proposition~\ref{prop:gap} gives
\(-F'_+(\beta)=\lambda'(\beta)- f'_+(\beta)>0\). Lemma~\ref{lem:path-disorder}
then shows that the average disorder seen along
the path on the time interval \(I\) lies below \(\lambda'(\beta)-|F'_+(\beta)|/2\)
with high probability under the joint law of the disorder and polymer path. 
However, this heuristic has a gap because the conditional overlap \(r_{N,I}^\omega(S)\) 
may be small only on an event with small probability, in which case the expected value
of the average disorder seen along the polymer path may not exceed the upper bound
\(\lambda'(\beta)-|F'_+(\beta)|/2\) mentioned above. The key new idea is to introduce a 
weight \(w_\delta(S):=(r_{N,I}^\omega(S)+\delta)^{-a}\) that gives 
more weight to paths with smaller values of \(r_{N,I}^\omega(S)\). In particular, 
if \(r_{N,I}^\omega(S)\) can be arbitrarily close to $0$ with a probability bounded away from $0$
as $N\to\infty$, then as we send $\delta\downarrow 0$, the weighted measure will concentrate most 
of its mass on configurations of $(\omega, S)$ with small conditional overlap. The heuristic
can then be made rigorous by comparing upper and lower bounds on the expected value
of the average disorder seen along the polymer path under this weighted measure.

\begin{proof}[Proof of Proposition~\ref{prop:direct-conditional-overlap}]
Fix \(\eta_0,\delta\in(0,1]\) and an interval \(I\) with \(|I|\geq\eta_0N\). 
Define the average disorder along the polymer path \(S\) on \(I\) by
\begin{equation}\label{eq:path-observable}
 H_I^\omega(S):=\frac1{|I|}\sum_{k\in I}\omega(k,S_k).
\end{equation}
We first outline the proof and then justify the estimates below.
Lemma~\ref{lem:path-disorder} and Markov's inequality imply that,
with probability tending to one under the joint law of disorder and the
polymer path,
\begin{equation}\label{eq:direct-typical-disorder}
 H_I^\omega(S)\leq f'_+(\beta)+\frac{|F'_+(\beta)|}{2}
 =\lambda'(\beta)-\frac{|F'_+(\beta)|}{2}.
\end{equation}
Note that \(F'_+(\beta)<0\) by Proposition~\ref{prop:gap}.

Next we introduce the weight factor
\begin{equation}\label{eq:415}
 w_\delta(S):=(r_{N,I}^\omega(S)+\delta)^{-a} \leq \delta^{-a},
\end{equation}
where \(a\in(0,1)\) will be chosen below. On the event
\(\{r_{N,I}^\omega(S)\leq\delta\}\), this weight is at least
\((2\delta)^{-a}\). Hence
\begin{equation}\label{eq:direct-probability-from-weight}
 \E\!\left[\mathbf{P}_N^\omega(r_{N,I}^\omega(S)\leq\delta)\right]
 \leq(2\delta)^a\E\!\left[\mathbf{E}_N^\omega[w_\delta]\right].
\end{equation}
Therefore, for each fixed \(\eta_0,\delta\in(0,1]\), it suffices to bound the mean weight
$\E\!\left[\mathbf{E}_N^\omega[w_\delta]\right]$ uniformly in \(I\) for all sufficiently
large \(N\), with a bound independent of \(\eta_0\) and \(\delta\). We achieve this by comparing
upper and lower bounds on $\E\!\left[\mathbf{E}_N^\omega[w_\delta H_I^\omega]\right]$.

On the one hand, \eqref{eq:path-disorder-upper} and $w_\delta \leq \delta^{-a}$ give
\begin{equation}\label{eq:direct-weighted-upper}
 \E\!\left[\mathbf{E}_N^\omega[w_\delta H_I^\omega]\right]
 \leq\left(\lambda'(\beta)-\frac{|F'_+(\beta)|}{2}\right)
       \E\!\left[\mathbf{E}_N^\omega[w_\delta]\right]+o(1)\delta^{-a},
\end{equation}
uniformly over \(|I|\geq\eta_0N\) as $N\to\infty$. On the other hand, 
as in the proof of Lemma~\ref{lem:infinite-site}, we can decompose
the expectation according to the sites \((k,S_k)\) visited by \(S\).
The calculation leading to \eqref{eq:one-site-conditional-law} identifies
the tilting of the disorder law at a visited site.
Lemma~\ref{lem:direct-one-variable} below gives the analogous estimate with
the additional weight factor \(w_\delta\). For $a$ in \eqref{eq:415} chosen small enough, 
averaging along the path on the time interval $I$ will give
\begin{equation}\label{eq:direct-weighted-lower}
 \E\!\left[\mathbf{E}_N^\omega[w_\delta H_I^\omega]\right]
 \geq\left(\lambda'(\beta)-\frac{|F'_+(\beta)|}{4}\right)
       \E\!\left[\mathbf{E}_N^\omega[w_\delta]\right]-K
\end{equation}
for some \(K\) uniform in \(N,I,\delta\). Combining \eqref{eq:direct-weighted-upper} and \eqref{eq:direct-weighted-lower} 
then gives
\begin{equation}\label{eq:direct-weight-limit}
 \limsup_{N\to\infty}\sup_{|I|\geq\eta_0N}
 \E\!\left[\mathbf{E}_N^\omega[w_\delta]\right]
 \leq\frac{4K}{|F'_+(\beta)|}.
\end{equation}
Together with \eqref{eq:direct-probability-from-weight}, this gives the required bound in
\eqref{eq:direct-conditional-tail}.

We now give the proof of \eqref{eq:direct-weighted-upper} and \eqref{eq:direct-weighted-lower}
to conclude the proof of Proposition~\ref{prop:direct-conditional-overlap}.
\medskip

\emph{Step 1: The weighted upper bound \eqref{eq:direct-weighted-upper}.}
Applying \eqref{eq:path-disorder-upper} with \(\varepsilon=|F'_+(\beta)|/2\)
and using \eqref{eq:gap}, we obtain
\begin{equation}\label{eq:direct-path-shortfall}
 \varepsilon_N
 :=\sup_{|I|\geq\eta_0N}
 \E\!\left[\mathbf{E}_N^\omega\!\left[
 \left(H_I^\omega-\lambda'(\beta)+\frac{|F'_+(\beta)|}{2}\right)^+
 \right]\right]
 \longrightarrow0.
\end{equation}
Since \(w_\delta\leq\delta^{-a}\), this gives
\begin{equation}\label{eq:direct-weighted-upper-error}
 \E[\mathbf{E}_N^\omega[w_\delta H_I^\omega]]
 \leq\left(\lambda'(\beta)-\frac{|F'_+(\beta)|}{2}\right)
       \E[\mathbf{E}_N^\omega[w_\delta]]
       +\delta^{-a}\varepsilon_N.
\end{equation}
This proves \eqref{eq:direct-weighted-upper} for each fixed \(\delta>0\).

\emph{Step 2: The weighted lower bound \eqref{eq:direct-weighted-lower}.}
To prove \eqref{eq:direct-weighted-lower}, we first write
\[
 \E\!\left[\mathbf{E}_N^\omega[w_\delta(H_I^\omega-\lambda'(\beta))]\right]
 =\frac1{|I|}\sum_{k\in I} \sum_{S\in \mathcal P_N}
 \E\!\left[\mathbf{P}_N^\omega(\{S\}) w_\delta(S)(\omega(k,S_k)-\lambda'(\beta))\right].
\]
For each realization of the random walk path \(S\) and for each time $k\in I$, we will lower bound the 
contribution from the site $(k, S_k)$ by conditioning on the disorder outside
$(k, S_k)$ and considering the law of $\omega(k, S_k)$ tilted by the polymer visit probability 
$ \mathbf{P}_N^\omega(k,S_k)$ (see \eqref{eq:polymer-visit-probability}). 

Denote \(Y:=Y(k,S_k)=e^{\beta\omega(k,S_k)}\) and
\(Z:=Z_{0,N}^\omega(0,\1)\). As functions of \(Y\),
\begin{equation}\label{eq:direct-linear-weights}
 \mathbf{P}_N^\omega(k,S_k)=\frac{\alpha Y}{1-\alpha+\alpha Y},\qquad
 Z=C_1(1-\alpha+\alpha Y),\qquad
 Z\mathbf{P}_N^\omega(\{S\})=C_2Y,
\end{equation}
where as in \eqref{eq:one-site-visit-probability}, \(\alpha\) is the probability of the polymer 
visiting $(k, S_k)$ after setting disorder at $(k, S_k)$ to $0$, and  \(C_1,C_2>0\) depend only on the 
disorder outside \((k,S_k)\).

The weight \(w_\delta=(r_{N,I}^\omega(S)+\delta)^{-a}\) can also be written in terms of $Y$, noting that 
\[
 Z(r_{N,I}^\omega(S)+\delta)
 =\sum_{\tilde S\in\mathcal P_N}
 Z\mathbf{P}_N^\omega(\{\tilde S\})(R_I(S,\tilde S)+\delta) = C_3 Y +C_4.
\]
Therefore $w_\delta= Z^a (C_3 Y +C_4)^{-a}$ and we can write
\begin{equation}\label{eq:direct-weighted-probability}
 \begin{aligned}
 \mathbf{P}_N^\omega(\{S\})w_\delta(S)
 =\frac{Z\mathbf{P}_N^\omega(\{S\})}
 {Z^{1-a} (C_3 Y +C_4)^a}
 =C_S\frac{Y}{(1-\alpha+\alpha Y)^{1-a}(1-c+cY)^a},
 \end{aligned}
\end{equation}
where \(C_S>0\) and $c, \alpha \in [0, 1]$ are independent of \(Y\). The key observation 
is that, when $a, \alpha$ are close to $0$, the combined weight $\mathbf{P}_N^\omega(\{S\})w_\delta(S)$ 
is almost proportional to $Y$, similar to $\mathbf{P}_N^\omega(k,S_k)$ when $\alpha$ is close to $0$,
which leads to exponential tilting of the disorder $\omega(k, S_k)$. 

We will now bound \(\E_{(k,S_k)}[\mathbf{P}_N^\omega(\{S\})w_\delta(S)(\omega(k,S_k)-\lambda'(\beta))]\) (expectation with respect to $\omega(k, S_k)$ only)
from below by applying Lemma~\ref{lem:direct-one-variable}, whose assumption is satisfied
since  \(\E[(1+Y)|\omega|]<\infty\) by the fact that \(\beta\) lies in the interior of the domain of \(\lambda\). 
More precisely, Lemma~\ref{lem:direct-one-variable} allows us to fix
\(a\in(0,1)\) and \(K<\infty\) that depend only on \(d,\beta\) and the disorder law, such that
\begin{equation}\label{eq:425}
 \begin{aligned}
 &\E_{(k,S_k)}\!\left[\mathbf{P}_N^\omega(\{S\})w_\delta(S)
                  (\lambda'(\beta)-\omega(k,S_k))\right] \\
 \leq\ & \frac{|F'_+(\beta)|}{4}
       \E_{(k,S_k)}[\mathbf{P}_N^\omega(\{S\})w_\delta(S)]
       +K\E_{(k,S_k)}\!\left[\mathbf{P}_N^\omega(\{S\})w_\delta(S)
                            \mathbf{P}_N^\omega(k,S_k)\right].
 \end{aligned}
\end{equation}
This follows from \eqref{eq:direct-one-variable} below with
\(g(x):=x\), \(m=\lambda'(\beta)\), \(\varepsilon=|F'_+(\beta)|/4\), and the identification
(cf.\ \eqref{eq:direct-linear-weights} and \eqref{eq:direct-weighted-probability})
\[
 C_SV=\mathbf{P}_N^\omega(\{S\})w_\delta(S),
 \qquad Q=\mathbf{P}_N^\omega(k,S_k).
\]
Rearranging terms in the bound gives
\[
 \begin{aligned}
 &\E_{(k,S_k)}\!\left[\mathbf{P}_N^\omega(\{S\})w_\delta(S)
                  \omega(k,S_k)\right]\\
 \geq\ & \left(\lambda'(\beta)-\frac{|F'_+(\beta)|}{4}\right)
       \E_{(k,S_k)}[\mathbf{P}_N^\omega(\{S\})w_\delta(S)]
       -K\E_{(k,S_k)}\!\left[\mathbf{P}_N^\omega(\{S\})w_\delta(S)
                            \mathbf{P}_N^\omega(k,S_k)\right].
 \end{aligned}
\]
The terms are integrable because \(w_\delta\leq\delta^{-a}\),
\(\E[|\omega|]<\infty\), and \(\mathcal P_N\) is finite.
We can therefore average over the other disorder variables, sum over
\(S\), and average over \(k\in I\) to obtain
\eqref{eq:direct-weighted-lower}.
The term multiplied by \(K\) contributes at most \(K\), since
\eqref{eq:conditional-overlap} gives
\begin{equation}\label{eq:direct-weighted-overlap}
 \frac1{|I|}\sum_{k\in I}w_\delta(S)\mathbf{P}_N^\omega(k,S_k)
 =w_\delta(S)r_{N,I}^\omega(S)
 \leq(r_{N,I}^\omega(S))^{1-a}\leq1.
\end{equation}

This completes the proof of \eqref{eq:direct-weighted-upper} and
\eqref{eq:direct-weighted-lower}. Consequently, \eqref{eq:direct-weight-limit}
holds, and \eqref{eq:direct-probability-from-weight} gives
\eqref{eq:direct-conditional-tail} with \(C:=2^{a+2}K/|F'_+(\beta)|\).
\end{proof}

\medskip

We now state the lemma that bounds expectation with respect to disorder at one site,
which was used in \eqref{eq:425}. We formulate it for a general function of the disorder
\(g\), which will be needed later in Section~\ref{sec:boundary}.

\begin{lemma}\label{lem:direct-one-variable}
For any \(\beta>0\) with $\lambda(\beta)<\infty$, let $\omega$ be a disorder variable and 
let \(Y:=e^{\beta\omega}\).
Let \(g:\R\to\R\) be measurable with \(\E[(1+Y)|g(\omega)|]<\infty\).
Set \(m:=\E[Yg(\omega)]/\E[Y]\). For \(a,\alpha,c\in[0,1]\), define
\[
 V:=\frac{Y}{(1-\alpha+\alpha Y)^{1-a}(1-c+cY)^a},
 \qquad Q:=\frac{\alpha Y}{1-\alpha+\alpha Y}.
\]
For every \(\varepsilon>0\), there exist \(a_0\in(0,1)\) and
\(K<\infty\), such that, for all \(0\leq a\leq a_0\) and \(\alpha,c\in[0,1]\),
\begin{equation}\label{eq:direct-one-variable}
 \E[V(m-g(\omega))]
 \leq\varepsilon\E[V]
       +K\E[VQ].
\end{equation}
\end{lemma}

\begin{proof}
The basic idea is to first choose $a$ and $\alpha$ close to $0$, which leads to the term $\varepsilon\E[V]$,
and then bound the contribution when $a$ is small, but $\alpha$ and $c$ are arbitrary, which leads to the term
$K\E[VQ]$.

Note that both \(1-\alpha+\alpha Y\) and \(1-c+cY\) lie between
\(\min\{1,Y\}\) and \(\max\{1,Y\}\), so
\[
 \min\{1,Y\}\leq V\leq\max\{1,Y\}
 \qquad\text{for all }a,\alpha,c\in[0,1].
\]
Dominated convergence shows that the expectations of \(V\), \(Vg\), and \(VQ\),
which are dominated respectively by \(1+Y\), \((1+Y)|g(\omega)|\) and
\(1+Y\), are continuous in \((a,\alpha,c)\in[0,1]^3\). The ratio
\(\E[Vg(\omega)]/\E[V]\) is also continuous, since
\(\E[V]\geq\E[\min\{1,Y\}]>0\).

At \(a=\alpha=0\), we have \(V=Y\) for every \(c\), and hence
\(\E[Vg(\omega)]/\E[V]=m\). Uniform continuity gives
\(a_0,\alpha_0\in(0,1)\) such that
\[
 \left|m-\frac{\E[Vg(\omega)]}{\E[V]}\right|
 \leq\varepsilon
 \quad\text{if }0\leq a\leq a_0,\ 0\leq \alpha\leq \alpha_0,\ 0\leq c\leq1.
\]
Since \(V,Q>0\) for \(\alpha\geq\alpha_0\), the ratio
\(\E[V(m-g(\omega))]/\E[VQ]\) is continuous on the compact set
\([0,a_0]\times[\alpha_0,1]\times[0,1]\) and hence bounded above. Choosing \(K\) sufficiently
large proves \eqref{eq:direct-one-variable} for \(\alpha\geq\alpha_0\). Together with the bound for
\(\alpha\leq\alpha_0\), this proves the lemma.
\end{proof}

\Needspace{10\baselineskip}
The proof of Proposition~\ref{prop:direct-conditional-overlap} also gives
the following corollary: the conditional overlap bound
\eqref{eq:direct-conditional-tail} holds when the average of \(g(\omega)\) (instead of $\omega$)
along the polymer path stays below its mean under the exponentially tilted
disorder law, in the sense specified below. We will apply it with a bounded
\(g\) in Section~\ref{sec:boundary} to treat \(\beta\) at the boundary of
the domain of \(\lambda\).

\begin{corollary}[A criterion for conditional overlap]
\label{cor:observable-overlap}
Let \(\beta>0\) with \(\lambda(\beta)<\infty\) and let \(g:\R\to\R\)
satisfy \(\E[(1+Y_\beta)|g(\omega)|]<\infty\), where
\(Y_\beta=e^{\beta\omega-\lambda(\beta)}\).
Write \(m_g:=\E[Y_\beta g(\omega)]\) and set
\(H_{I,g}^\omega(S):=|I|^{-1}\sum_{k\in I}g(\omega(k,S_k))\)
for time intervals \(I\subseteq\{1,\ldots,N\}\).
Suppose there exists \(\kappa>0\) such that for every fixed
\(\eta_0\in(0,1]\),
\begin{equation}\label{eq:observable-path-average}
 \sup_{|I|\geq\eta_0N}
 \E\!\left[\mathbf E_N^\omega\!\left[
    (H_{I,g}^\omega-m_g+\kappa)^+
 \right]\right]\xrightarrow[N\to\infty]{}0.
\end{equation}
Then there exist \(a\in(0,1)\) and \(C<\infty\), depending only on the
model, \(g\), and \(\kappa\), such that the conditional overlap bound
\eqref{eq:direct-conditional-tail} holds for every fixed
\(\eta_0,\delta\in(0,1]\).
\end{corollary}

\begin{proof}
Use the weight \(w_\delta\) from \eqref{eq:415}. The hypothesis
\eqref{eq:observable-path-average} and \(w_\delta\leq\delta^{-a}\) give
\begin{equation}\label{eq:observable-weighted-upper}
 \E[\mathbf E_N^\omega[w_\delta H_{I,g}^\omega]]
 \leq(m_g-\kappa)\E[\mathbf E_N^\omega[w_\delta]]
       +o(1)\delta^{-a}.
\end{equation}
Applying Lemma~\ref{lem:direct-one-variable} with
\(\varepsilon=\kappa/2\) to the factorization
\eqref{eq:direct-weighted-probability}, and averaging over paths and
times \(k\in I\), gives, for \(a\in(0,1)\) sufficiently small,
\begin{equation}\label{eq:observable-weighted-lower}
 \E[\mathbf E_N^\omega[w_\delta H_{I,g}^\omega]]
 \geq(m_g-\kappa/2)\E[\mathbf E_N^\omega[w_\delta]]-K,
\end{equation}
where the error is at most \(K\) by \eqref{eq:direct-weighted-overlap}. Both bounds are uniform over
\(|I|\geq\eta_0N\). Comparing them gives
\begin{equation}\label{eq:observable-weight-bound}
 \frac{\kappa}{2}\E[\mathbf E_N^\omega[w_\delta]]
 \leq K+o(1)\delta^{-a}.
\end{equation}
Taking \(N\to\infty\) for each fixed \(\delta\) and using
\eqref{eq:direct-probability-from-weight} proves the assertion.
\end{proof}

\subsection{Mean overlap on all macroscopic intervals}\label{sec:finite-mean-overlap}

We now prove Theorem~\ref{thm:main}(1)(b) when \(\beta\) lies in the interior of
the domain of \(\lambda\).

\begin{proof}[Proof of Theorem~\ref{thm:main}(1)(b) at interior temperatures]
Proposition~\ref{prop:supercritical-gap} gives
\(F(\beta)<0\) in the strong disorder regime, so
Proposition~\ref{prop:direct-conditional-overlap} applies.
To pass the supremum over time intervals with $|I|\geq \eta N$ inside the expectation with respect
to disorder, we fix a partition of the full time interval.  Fix \(\eta\in(0,1]\), put \(L_0:=\lceil4/\eta\rceil\) and \(n_0:=0\),
and, for \(N\geq2L_0\), set
\[
 n_j:=\lfloor jN/L_0\rfloor,\qquad I_j:=(n_{j-1},n_j]\cap\Z,
 \qquad 1\leq j\leq L_0.
\]
An interval of length at least \(\eta N\) must contain a whole time block $I_j$ for some $1\leq j\leq L_0$. 
We then have the comparisons 
\begin{equation}\label{eq:interval-containing-block}
 R_{N,I}^\omega\geq\frac{|I_j|}{|I|}R_{N,I_j}^\omega
                 \geq\frac{R_{N,I_j}^\omega}{2L_0},\qquad
 R_I(S,\tilde S)\geq\frac{R_{I_j}(S,\tilde S)}{2L_0}.
\end{equation}
For any fixed interval \(I\), the identity
\(R_{N,I}^\omega=\mathbf{E}_N^\omega[r_{N,I}^\omega(S)]\) implies
\begin{equation}\label{eq:conditional-to-mean}
 \PP(R_{N,I}^\omega\leq\delta)
 \leq2\E[\mathbf{P}_N^\omega(r_{N,I}^\omega(S)\leq2\delta)],
\end{equation}
because on the event \(\{R_{N,I}^\omega\leq\delta\}\), Markov's inequality gives
$$
\mathbf{P}_N^\omega(r_{N,I}^\omega(S)>2\delta) \leq\frac{1}{2\delta} \mathbf{E}_N^\omega[r_{N,I}^\omega(S)] =\frac{1}{2\delta} R_{N,I}^\omega \leq1/2,
$$
and hence $\mathbf{P}_N^\omega(r_{N,I}^\omega(S)\leq2\delta)>1/2$. Thus $1_{\{R_{N,I}^\omega\leq\delta\}} \leq 2 \mathbf{P}_N^\omega(r_{N,I}^\omega(S)\leq2\delta)$.

By \eqref{eq:interval-containing-block} and \eqref{eq:conditional-to-mean},
\[
 \begin{aligned}
 \PP\!\left(\min_{|I|\geq\eta N}R_{N,I}^\omega\leq\delta\right)
 \leq\sum_{j=1}^{L_0}\PP(R_{N,I_j}^\omega\leq2L_0\delta)
 \leq2\sum_{j=1}^{L_0}
 \E[\mathbf{P}_N^\omega(r_{N,I_j}^\omega(S)\leq4L_0\delta)].
 \end{aligned}
\]
Since \(|I_j|\geq N/(2L_0)\), Proposition~\ref{prop:direct-conditional-overlap}
applies with \(\eta_0=1/(2L_0)\). Taking \(\limsup_{N\to\infty}\) and then
\(\delta\downarrow0\) proves \eqref{eq:positive}.
Together with Section~\ref{sec:vanishing-overlap}, this proves
Theorem~\ref{thm:main} for $\beta$ in the interior of the domain of $\lambda(\cdot)$. 
\end{proof}

\subsection{The boundary of the moment domain}\label{sec:boundary}

We now complete the proof of Theorem~\ref{thm:main} for the case
\(\lambda(\beta)<\infty\), but \(\lambda(\beta+t)=\infty\) for every \(t>0\).
The key idea is to introduce a bounded perturbation \(t h(\omega)\) to the
site energy, so that the perturbed model has finite annealed free energy
for all $t\in\R$. The free energy and overlap arguments developed
so far can all be adapted to this perturbed model by varying $t$ near zero and considering the average
of $h(\omega)$ (instead of $\omega$) along the polymer path.

\emph{The bounded perturbation.} Define
\begin{equation}\label{eq:auxweights}
 \begin{gathered}
 h(x):=\frac{x}{1+|x|},\qquad
 \Lambda(t):=\log\E[e^{\beta\omega+t h(\omega)}],\\
 Y_{\beta,t}(k,x):=e^{\beta\omega(k,x)+t h(\omega(k,x))-\Lambda(t)}.
 \end{gathered}
\end{equation}
Note that \(h\) is strictly increasing and \(1\)-Lipschitz, with \(|h|\leq1\). 
Thus \(\Lambda\) is finite and smooth for all \(t\in\R\), and
\begin{equation}\label{eq:m_t}
 \Lambda'(t)=\E[h(\omega)Y_{\beta,t}].
\end{equation}
Denote the perturbed partition function by
\begin{equation}\label{eq:auxpartition}
 \mathcal Z_{m,n}^{\omega,t}(x,\1)
 :=\mathbf{E}_{(m,x)}\!\left[\exp\left\{\sum_{k=m+1}^n
 [\beta\omega(k,S_k)+t h(\omega(k,S_k))]\right\}\right],
\end{equation}
and abbreviate \(\mathcal Z_N^{\omega,t}:=\mathcal Z_{0,N}^{\omega,t}(0,\1)\).
Let \(\mathbf{P}_N^{t,\omega}\) be its quenched path measure, and set
\begin{gather}
 f_{h,N}(t):=\frac1N\E[\log\mathcal Z_N^{\omega,t}],\qquad
 F_{h,N}(t):=f_{h,N}(t)-\Lambda(t),\label{eq:auxFE}\\
 R_N^{t,\omega}:=\frac1N\sum_{k=1}^N\sum_x\mathbf{P}_N^{t,\omega}(S_k=x)^2.
 \label{eq:auxoverlap}
\end{gather}
At \(t=0\), these quantities agree with their counterparts in the original model at inverse temperature $\beta$.
The perturbed site energy \(\beta\omega+t h(\omega)\) has finite polynomial moments by
\eqref{eq:assumptions}, and \(\E[e^{\beta\omega+t h(\omega)}]<\infty\).
The convergence theorem cited for \eqref{eq:raw-freeenergy} therefore gives
\begin{equation}\label{eq:aux-randomFE}
 \frac1N\log\mathcal Z_N^{\omega,t}\longrightarrow f_h(t)
 \quad\text{a.s.\ and in }L^1(\PP),\qquad
 F_h(t):=f_h(t)-\Lambda(t)\leq0.
\end{equation}
Note that \(f_h\) is convex and \(1\)-Lipschitz, since each \(f_{h,N}\)
has these properties by \eqref{eq:auxpartition} and \(|h|\leq1\).
Also, \(F_h(0)=F(\beta)\).

\emph{Bounds on the free energy and its derivative.}
We prove the analogues of \eqref{eq:polymerresponse} and \eqref{eq:Cesaro}
for the perturbed model: there exists \(c>0\) such that, for every
\(\varepsilon>0\), there exists \(C_\varepsilon<\infty\) such that 
the following bounds hold uniformly for \(|t|\leq\beta/2\):
\begin{gather}
 c\E[R_N^{t,\omega}]\leq\Lambda'(t)-f'_{h,N}(t),
 \label{eq:aux-overlap-bound}\\
 -F_{h,N}(t)\leq\varepsilon+
       \frac{C_\varepsilon}N\sum_{n=1}^N\E[R_n^{t,\omega}].
 \label{eq:aux-freeenergy-bound}
\end{gather}
Since \(|h|\leq1\), $Y_{\beta,t}(k,x)$ as defined in \eqref{eq:auxweights} satisfies
\begin{equation}\label{eq:uniformweights}
 e^{-\beta}Y_\beta\leq Y_{\beta,t}\leq e^{\beta}Y_\beta.
\end{equation}
This gives uniform integrability, uniformly bounded second moments of
\(\log^-Y_{\beta,t}\), and \(\inf_{|t|\leq\beta/2}\E[\sqrt{Y_{\beta,t}}]>0\).
The proofs of Lemmas~\ref{lem:defect} and~\ref{lem:deletion} apply unchanged
with \(Y_\beta\) replaced by \(Y_{\beta,t}\), which give
\eqref{eq:aux-freeenergy-bound}.
For \eqref{eq:aux-overlap-bound}, the adaptation of the proof of
Lemma~\ref{lem:response} requires checking that its one-site calculation
and lower bounds remain valid for the perturbed model. The one-site formula
\eqref{eq:scalarq} holds with \(e^{\beta\omega}\) replaced by
\(e^{\beta\omega+t h(\omega)}\). The calculation leading to
\eqref{eq:twocopy} also applies with \(\lambda'(\beta)\), \(\omega\), and
\(Y_\beta\) replaced by \(\Lambda'(t)\), \(h(\omega)\), and
\(Y_{\beta,t}\), respectively.
For an independent copy \(\omega'\), the \(1\)-Lipschitz property of \(h\) gives
\begin{equation}\label{eq:increasingweights}
 \log Y_{\beta,t}-\log Y_{\beta,t}'
 \geq\frac{\beta}{2}(\omega-\omega')>0\qquad\text{if }\omega>\omega'.
\end{equation}
Thus \(h(\omega')-h(\omega)\) and \(Y_{\beta,t}'-Y_{\beta,t}\) have the
same sign. Under the same restrictions on \(\omega'\) as in
\eqref{eq:kernelbelow} and \eqref{eq:kernelabove}, the values of
\(h(\omega)\) and \(h(\omega')\) are separated by a positive amount.
Together with \eqref{eq:uniformweights}--\eqref{eq:increasingweights},
this keeps the coefficients in those lower bounds uniformly positive
for \(|t|\leq\beta/2\). Boundedness of \(h\) justifies differentiation.
We have therefore established \eqref{eq:aux-overlap-bound}--\eqref{eq:aux-freeenergy-bound},
the analogues of \eqref{eq:polymerresponse} and \eqref{eq:Cesaro}
for the perturbed model.

\emph{Vanishing overlap when \(F(\beta)=0\).}
Since \(F_h(0)=0\), we have \(f_h(0)=\Lambda(0)\). Together with
\(f_h\leq\Lambda\), convexity gives \(f_h'(0)=\Lambda'(0)\). The secant bounds
\eqref{eq:convex-secants} give \(f'_{h,N}(0)\to\Lambda'(0)\).
Applying \eqref{eq:aux-overlap-bound} at \(t=0\) yields
\begin{equation}\label{eq:boundary-zero-overlap}
 0\leq c\E[R_N^\omega]
 \leq\Lambda'(0)-f'_{h,N}(0)\longrightarrow0,
\end{equation}
which proves Theorem~\ref{thm:main}(2).

\emph{The free energy derivative gap when \(F(\beta)<0\).}
We now prove the analogue of \eqref{eq:gap}.
Combining \eqref{eq:aux-overlap-bound} and \eqref{eq:aux-freeenergy-bound}
and sending \(N\to\infty\) at differentiability points \(t\) of \(f_h\),
as in the proof of Proposition~\ref{prop:gap}, gives
\begin{equation}\label{eq:aux-gapbound}
 -F_h(t)\leq\varepsilon+
       \frac{C_\varepsilon}{c}\bigl(\Lambda'(t)-f_h'(t)\bigr).
\end{equation}
Take \(\varepsilon=-F(\beta)/2\) and let \(t\downarrow0\) through such
points. Continuity of \(F_h,\Lambda'\) and right continuity of the
derivative of the convex function \(f_h\) give
\begin{equation}\label{eq:aux-gap}
 f'_{h,+}(0)<\Lambda'(0).
\end{equation}

\emph{The conditional overlap bound.}
Fix \(\eta_0\in(0,1]\) and set
\(\kappa:=(\Lambda'(0)-f'_{h,+}(0))/2>0\).
Corollary~\ref{cor:observable-overlap}, with \(g=h\), gives the conditional
overlap bound \eqref{eq:direct-conditional-tail} for the original polymer
once we prove the following analogue of \eqref{eq:path-disorder-upper}:
\begin{equation}\label{eq:boundary-path-average}
 \sup_{|I|\geq\eta_0N}
 \E\!\left[\mathbf E_N^\omega\!\left[
 (H_{I,h}^\omega-\Lambda'(0)+\kappa)^+\right]\right]\longrightarrow0,
\end{equation}
where \(H_{I,h}^\omega\) is defined in that corollary.
Choose \(t\in(0,\beta/2]\) so that
\([f_h(t)-f_h(0)]/t<\Lambda'(0)-\kappa\).
By the exponential moment argument in the proof of
Lemma~\ref{lem:path-disorder}, it suffices to prove the analogue of
\eqref{eq:interval-freeenergy}:
\begin{equation}\label{eq:boundary-interval-freeenergy}
 \sup_{|I|\geq\eta_0N}\E\!\left[\left|
 \frac1{|I|}\log\mathbf E_N^\omega[e^{t|I|H_{I,h}^\omega}]
       -[f_h(t)-f_h(0)]\right|\right]\longrightarrow0.
\end{equation}
For an interval \(I\subseteq\{1,\ldots,N\}\), define
\begin{equation}\label{eq:boundary-interval-partition}
 \mathcal Z_{0,N;I}^{\omega,t}(0,\1)
 :=\mathbf{E}_{(0,0)}\!\left[\exp\left\{
 \beta\sum_{k=1}^N\omega(k,S_k)+t\sum_{k\in I}h(\omega(k,S_k))\right\}\right].
\end{equation}
As in \eqref{eq:path-disorder-mgf},
\begin{equation}\label{eq:boundary-mgf}
 \mathbf E_N^\omega[e^{t|I|H_{I,h}^\omega}]
 =\frac{\mathcal Z_{0,N;I}^{\omega,t}(0,\1)}{Z_{0,N}^\omega(0,\1)}.
\end{equation}
To prove \eqref{eq:boundary-interval-freeenergy}, we adapt the proof of
Lemma~\ref{lem:interval-freeenergy}. The exponential moment bound
\eqref{eq:interval-martingale-moments} requires a finite negative moment of
\(Y_{\beta,t}\). Choose \(0<\rho\leq1\) with \(\rho\beta\leq a\), where
\(a\) is from \eqref{eq:assumptions}. We have
\begin{equation}\label{eq:boundary-negative-moment}
 \E[Y_{\beta,t}^{-\rho}]
 \leq e^{\rho(|\Lambda(t)|+|t|)}\E[e^{-\rho\beta\omega}]<\infty.
\end{equation}
Thus \eqref{eq:interval-martingale-moments} holds with \(Y_{\beta+t}\)
replaced by \(Y_{\beta,t}\). The proof of
Lemma~\ref{lem:interval-freeenergy}, using \eqref{eq:aux-randomFE},
therefore gives \eqref{eq:boundary-interval-freeenergy}, and hence
\eqref{eq:boundary-path-average}.
Corollary~\ref{cor:observable-overlap}, with \(g=h\) and \(m_g=\Lambda'(0)\), gives
\eqref{eq:direct-conditional-tail}. In strong disorder,
Proposition~\ref{prop:supercritical-gap} gives \(F(\beta)<0\), so the
finite-partition argument of Section~\ref{sec:finite-mean-overlap}
proves Theorem~\ref{thm:main}(1)(b).
Together with the case \(F(\beta)=0\), this completes the proof of
Theorem~\ref{thm:main} at the boundary of the moment domain.
\qed

\section{Proof of Theorem~\ref{thm:favorites} on favorite paths}\label{sec:favorites}
\label{sec:favorite-construction}

Propositions~\ref{prop:infinite-conditional} and~\ref{prop:direct-conditional-overlap}
(see also Section~\ref{sec:boundary}) show that a sampled polymer path is
unlikely to have small conditional overlap on a macroscopic interval.
We use these estimates to prove Theorem~\ref{thm:favorites} by following the
sampling argument of Bates and Chatterjee~\cite[Section~6.1, proof of
Proposition~6.1]{BatesChatterjee20} and the splicing argument of
Bates~\cite[Section~3]{Bates21}. We first divide the time horizon into a
fixed number of intervals and sample finitely many candidate paths from
the polymer measure. For typical disorder, these candidates can be chosen
so that, with high probability, another independently sampled polymer path has
positive overlap with at least one candidate path on each interval. This candidate
path may depend on the interval. Bates's splicing argument then joins pieces of the
candidate paths into an enlarged collection of candidate paths, so that a single 
candidate will have positive overlap with the sampled polymer path on every
macroscopic interval.

\begin{proof}
\emph{Sampling candidate paths.}
Fix \(\eta,\varepsilon\in(0,1)\) and use the partition into
\(L_0=\lceil4/\eta\rceil\) time intervals \(I_1,\ldots,I_{L_0}\) defined in
Section~\ref{sec:finite-mean-overlap}.
We first prove the following analogue of \cite[(3.1)]{Bates21}: there exist
deterministic \(b\in(0,1/2)\) and
\(J_0\in\mathbb N\) such that, for every sufficiently large \(N\), with
disorder probability at least \(1-\varepsilon\), there is a family of nearest neighbour
paths \(D_1\subseteq\mathcal P_N\), with \(|D_1|\leq J_0\), that satisfy
\begin{equation}\label{eq:favorite-block-coverage}
 \mathbf P_N^\omega\!\left(
 \bigcap_{j=1}^{L_0}\bigcup_{s\in D_1}
 \{S:R_{I_j}(S,s)\geq b\}
 \right)\geq1-\varepsilon.
\end{equation}
To prove \eqref{eq:favorite-block-coverage}, conditional on \(\omega\), we 
sample \(J_0\) candidate paths \(\widetilde S^1,\ldots,\widetilde S^{J_0}\)
independently from \(\mathbf P_N^\omega\).
By the definition of $ r_{N,I_j}^\omega(S)$ in \eqref{eq:conditional-overlap} and
the fact that \(0\leq R_{I_j}\leq1\), we have
\[
 r_{N,I_j}^\omega(S)
 \leq b+\mathbf P_N^\omega\!\left(
 \{\widetilde S:R_{I_j}(S,\widetilde S)\geq b\}\right).
\]
Thus, for a fixed target path \(S\) with \(r_{N,I_j}^\omega(S)>2b\), the probability
that all $J_0$ candidate paths have overlap less than \(b\) with \(S\) on \(I_j\) is at
most \((1-b)^{J_0}\leq e^{-bJ_0}\).
Integrating over an independent path \(S\) with law \(\mathbf P_N^\omega\),
taking a union bound over the time intervals, and averaging over the disorder,
we obtain
\begin{equation}\label{eq:favorite-sampling-error}
\begin{aligned}
 &\E\!\left[(\mathbf P_N^\omega)^{\otimes(J_0+1)}
 \!\left(\exists\,1\leq j\leq L_0:
       \max_{1\leq i\leq J_0}R_{I_j}(S,\widetilde S^i)<b\right)\right]\\
 &\qquad\leq\sum_{j=1}^{L_0}
 \E\!\left[\mathbf P_N^\omega(r_{N,I_j}^\omega(S)\leq2b)\right]
 +L_0e^{-bJ_0}.
\end{aligned}
\end{equation}
We can choose \(b\) small and then \(J_0\) large enough, so that both terms on the
right-hand side of \eqref{eq:favorite-sampling-error} are at most
\(\varepsilon^2/2\) for all sufficiently large \(N\).
The bound on the sum follows from Proposition~\ref{prop:infinite-conditional}
when \(\lambda(\beta)=\infty\), and from
Propositions~\ref{prop:supercritical-gap} and~\ref{prop:direct-conditional-overlap}
otherwise (see also Section~\ref{sec:boundary}).

For each $\omega$, we can choose a set of $J_0$ candidate paths $D_1=\{\widetilde S^i\}_{1\leq i\leq J_0}$
that minimize $ \mathbf P_N^\omega (\exists\,1\leq j\leq L_0: \max_{1\leq i\leq J_0}R_{I_j}(S,\widetilde S^i)<b)$. By  
 \eqref{eq:favorite-sampling-error}, this implies 
\begin{equation}\label{eq:favorite-minimum-average}
\E\!\left[\mathbf P_N^\omega\!\left(
       \exists j:\max_{s\in D_1}R_{I_j}(S,s)<b\right)\right] \leq\varepsilon^2.
\end{equation}
Markov's inequality then gives
\begin{equation}\label{eq:favorite-selection-markov}
 \PP\!\left(\mathbf P_N^\omega\!\left(
       \exists j:\max_{s\in D_1}R_{I_j}(S,s)<b\right)>\varepsilon\right)
 \leq\frac{\varepsilon^2}{\varepsilon}=\varepsilon.
\end{equation}
Taking complements then gives \eqref{eq:favorite-block-coverage} with disorder
probability at least \(1-\varepsilon\). 

\Needspace{8\baselineskip}
\emph{Splicing the candidate paths.}
We now apply Bates's deterministic splicing construction
\cite[proof of Theorem~2.1, (3.7) and Claim~3.2]{Bates21} to enlarge the family of candidate paths. 
The construction joins segments of the candidate paths and uses only
nearest-neighbor path geometry.
For all sufficiently large \(N\), this construction gives deterministic \(J\in\mathbb N\) and \(b'>0\), depending
only on \(L_0,J_0,b\), and a family \(D\subseteq\mathcal P_N\), \(|D|\leq J\),
such that
\begin{equation}\label{eq:favorite-splicing}
 \bigcap_{j=1}^{L_0}\bigcup_{\tilde S\in D_1}
 \{S:R_{I_j}(S,\tilde S)\geq b\}
 \subseteq
 \bigcup_{\tilde S\in D}\bigcap_{j=1}^{L_0}
 \{S:R_{I_j}(S,\tilde S)\geq b'\}.
\end{equation}
Here \(D_1\) is the candidate family in \eqref{eq:favorite-block-coverage},
and \(D\) is its enlargement by splicing.
The inclusion says that if a target path \(S\) has overlap at least \(b\) on each interval \(I_j\)
with a possibly different candidate from \(D_1\), then there is a single path
\(\tilde S\in D\) whose overlap with \(S\) is at least \(b'\) on every \(I_j\).

Every interval \(I\) of length at least \(\eta N\) contains one of the partition intervals \(I_j\).
For the candidate path \(\tilde S\) supplied by \eqref{eq:favorite-splicing},
\eqref{eq:interval-containing-block} gives
\begin{equation}\label{eq:favorite-macroscopic-comparison}
 R_I(S,\tilde S)\geq\frac{R_{I_j}(S,\tilde S)}{2L_0}
                 \geq\frac{b'}{2L_0}.
\end{equation}
Combining \eqref{eq:favorite-block-coverage} and \eqref{eq:favorite-splicing}
therefore gives \eqref{eq:favorites} with
\(\delta:=b'/(2L_0)\), after listing the paths in \(D\) as
\(S^1,\ldots,S^J\), allowing repetitions.
\end{proof}

\appendix

\section{Strong disorder and the free energy gap}\label{sec:phase}

In this appendix, we prove Proposition~\ref{prop:supercritical-gap} under
assumption \eqref{eq:assumptions}, namely that for disorder with 
\(\E[e^{a|\omega|}]<\infty\) for some \(a>0\), strong disorder implies 
\(F(\beta)<0\) whenever \(\beta>0\) and \(\lambda(\beta)<\infty\).
For \(d=1,2\), this follows from Lacoin~\cite{Lacoin10}.
For $d\geq 3$, Junk and Lacoin~\cite[Theorem~2.1 and Remark~2.2]{JunkLacoin26}
proved this implication assuming \(\lambda(t)<\infty\) for every
\(t\in\R\). Their proof uses the following tail bound in the strong disorder
regime~\cite[Theorem~4.4]{JunkLacoin26}. In the notation of
\eqref{eq:normalized-partition}, they show that for some \(c>0\),
\begin{equation}\label{eq:A1}
 \PP\!\left(\sup_{n,x}W_{0,n}^{\beta,\omega}(0,x)\geq u\right)
 \geq \frac{c}{u} \qquad \mbox{for all } \ u\geq1.
\end{equation}
The proof of this bound in \cite{JunkLacoin26} uses higher positive and negative moments
of \(Y_{\beta}(k,x):=e^{\beta\omega(k,x)-\lambda(\beta)}\) (recall from 
\eqref{eq:interior-weights}), which may not hold under our assumptions. 
Instead, Lemma~\ref{lem:phase-maxima} below gives a weaker tail bound
than \eqref{eq:A1} by comparing the expected maxima of the 
normalized point-to-plane and point-to-point partition functions. This is
enough to adapt the proof  of \cite{JunkLacoin26} to establish Proposition~\ref{prop:supercritical-gap}.

We now assume \(d\geq3\). Abbreviate \(Y_\beta(k,x)\) by $Y$ when there
is no ambiguity and set
$$
\sigma^2=\sigma(\beta)^2:=\E[(Y-1)^2]=e^{\lambda(2\beta)-2\lambda(\beta)}-1\in[0,\infty],
$$
which could be $\infty$. For \(m\in\mathbb N\cup\{\infty\}\), define
\begin{equation}\label{eq:phase-green-kernel}
 G_m(x,y):=\sum_{j=1}^{m}\mathbf{P}_{(0,x)}(S_{2j}=y).
\end{equation}
Then \(G_\infty(0,0)\) is the expected number of collisions between two independent
random walks $S$ and $\tilde S$ started at the origin:
\[
 G_\infty(0,0)=\sum_{j\geq1}\mathbf{P}_{(0,0)}^{\otimes2}(S_j=\tilde S_j)
 =\sum_{j\geq1}\mathbf{P}_{(0,0)}(S_{2j}=0)<\infty.
\]
Recall from \eqref{eq:normalized-partition} the point-to-point partition
functions \(W_n^\omega(x):=W_{0,n}^{\beta, \omega}(0,x)\), and 
define the maxima of the normalized point-to-plane
and point-to-point partition functions by 
\begin{equation}\label{eq:A2}
 M_N^\omega:=\max_{0\leq n\leq N}\sum_xW_n^\omega(x),\qquad
 M_N^{\mathrm{pt},\omega}:=\max_{0\leq n\leq N,x}W_n^\omega(x).
\end{equation}

\begin{lemma}\label{lem:phase-maxima}
If \(\sigma^2 G_\infty(0,0)>1\) with possibly $\sigma^2=\infty$, then there is \(C<\infty\) depending on the law of \(Y_\beta\), such that
\begin{equation}\label{eq:phase-maxima}
 \E[M_N^\omega]\leq C\E[M_N^{\mathrm{pt},\omega}]
 \qquad \mbox{for all } \ N\geq1.
\end{equation}
\end{lemma} 
\noindent
Note that Lemma~\ref{lem:phase-maxima} does not require \eqref{eq:assumptions}.
Apart from the stated condition on \(\sigma^2\), we only assume that \(\lambda(\beta)<\infty\).

We first deduce Proposition~\ref{prop:supercritical-gap} from Lemma \ref{lem:phase-maxima} and then
give its proof.

\begin{proof}[Proof of Proposition~\ref{prop:supercritical-gap}]
We adapt the proof of \cite[Theorem~2.1]{JunkLacoin26}, replacing the
tail bound in their Theorem~4.4 by Lemma~\ref{lem:phase-maxima}.
We explain how this lemma gives a weaker tail bound that is sufficient
to adapt their proof of Proposition~4.2. The subsequent steps in \cite{JunkLacoin26}
apply unchanged.

Assume strong disorder and we aim to show that \(F(\beta)<0\) (the converse is trivial). 
To apply Lemma~\ref{lem:phase-maxima}, we first verify the condition that \(\sigma^2 G_\infty(0,0)>1\).
The second-moment criterion gives weak disorder if \(\sigma^2 G_\infty(0,0)<1\)
\cite[Theorem~3.3]{Comets17}. If \(\sigma^2 G_\infty(0,0)=1\), then
\(\E[Y^2]=1+G_\infty(0,0)^{-1}<\infty\). The argument in
\cite[Appendix~A, proof of Theorem~B]{JunkLacoin26Bounded}, based on
\cite{BergerToninelli10,Birkner04,BirknerSun10}, then gives uniform
integrability of the martingale \(W_{0,N}^\omega(0,\1)\) and hence weak disorder.
Thus strong disorder forces \(\sigma^2 G_\infty(0,0)>1\).

Note that strong disorder implies that \((W_{0,N}^\omega(0,\1))_{N\in\mathbb N}\) is 
not uniformly integrable, and hence \(\E[\sup_n W_{0,n}^\omega(0,\1)]=\infty\).
Lemma~\ref{lem:phase-maxima}, together with monotone convergence as $N\uparrow\infty$,
then give \(\E[\sup_{n,x}W_n^\omega(x)]=\infty\). Consequently, for every
\(\rho>0\), there are arbitrarily large \(u\) such that
\begin{equation}\label{eq:phase-endpoint-tail}
 \PP(\sup_{n,x}W_n^\omega(x)>u)\geq u^{-1-\rho}.
\end{equation}

We next recover the conclusion of \cite[Proposition~4.2]{JunkLacoin26}:
for every \(\rho>0\), there exists \(C_\rho>0\) such that, for all
sufficiently large \(u\), there is a deterministic
\(1\leq s\leq C_\rho\log u\) with
\begin{equation}\label{eq:phase-short-block-tail}
 \PP(W_{0,s}^\omega(0,\1)>u)\geq u^{-1-\rho}.
\end{equation}

We now adapt the concatenation argument in the proof of
\cite[Proposition~6.1]{JunkLacoin26Bounded}. Fix \(\rho>0\), then we can find
\(v>1\) such that \eqref{eq:phase-endpoint-tail} holds with exponent
\(\rho/4\) and $u=v$. We then choose \(L\in\mathbb N\) large enough 
and relax the lower bound slightly to obtain
\[
 \PP(\max_{1\leq n\leq L,x}W_n^\omega(x)>v)\geq v^{-1-\rho/2}.
\]
On this event, stop at the first time \(n\leq L\) when
\(\max_x W_n^\omega(x)>v\). At that time, choose lexicographically the
first \(x\) for which \(W_n^\omega(x)>v\). Note that the disorder after this time 
is independent  of the past. The Markov property gives
\[
 W_{0,n+m}^\omega(0,y)
 \geq W_{0,n}^\omega(0,x)W_{n,n+m}^\omega(x,y).
\]
Apply this procedure \(k\) times, starting at \((0,0)\) and restarting
from each selected space-time point. If every iteration stops within
\(L\) further steps, then the product bound above gives a point-to-point
partition function greater than \(v^k\) by time \(kL\). Translation
invariance and independence then gives
\begin{equation}\label{eq:A7}
 \PP(\max_{1\leq n\leq kL,x}W_n^\omega(x)>v^k)
 \geq v^{-k(1+\rho/2)}\qquad(k\geq1).
\end{equation}
For any target level \(u\geq v\) in \eqref{eq:phase-short-block-tail}, we can find
$k=k(u)\in \mathbb N$ such that $v^{k-1} \leq u < v^k$, and hence 
$$
k(u) L\leq L\Big(1+\frac{\log u}{\log v}\Big) \leq \frac{2L}{\log v} \log u =: C_\rho \log u.
$$
With this choice of $C_\rho$, \eqref{eq:A7} then implies that for any $u\geq v$, 
\[
\begin{aligned}
 \max_{1\leq n\leq C_\rho\log u}\PP(W_{0,n}^\omega(0,\1)>u)
 & \geq
 \max_{1\leq n\leq k(u) L}\PP(W_{0,n}^\omega(0,\1)>v^k) \\
 & \geq \frac{1}{kL}  \PP(\max_{1\leq n\leq kL,x}W_n^\omega(x)>v^k) \\
 & \geq  \frac{v^{-k(1+\rho/2)}}{kL}
 \geq\frac{v^{-1-\rho/2}u^{-1-\rho/2}}{kL},
\end{aligned}
\]
where we used $W_{0,n}^\omega(0,\1)\geq \max_x W_n^\omega(x)$, and that $\max_{1\leq n\leq kL,x}W_n^\omega(x)>v^k$ implies $W_{0,n}^\omega(0,\1)> v^k$ for some $1\leq n\leq kL$. Since  \(k(u) L\leq C_\rho\log u\), the last bound is at least
\(u^{-1-\rho}\) for all $u$ sufficiently large, which proves \eqref{eq:phase-short-block-tail}.

To deduce \(F(\beta)<0\) from \eqref{eq:phase-short-block-tail}, we follow
\cite[Section~4.3 and the proof of Theorem~2.1 in Section~4.1]{JunkLacoin26}.
Using the size-biased path construction~\cite{Birkner04}, they construct an event 
that is rare under \(\PP\) and
typical under the size-biased law with density \(W_{0,N}^\omega(0,\1)\).
Their Lemma~3.2 converts these probability bounds into a fractional-moment
bound, and their Proposition~3.1, based on \cite{CometsVargas06}, yields
\(F(\beta)<0\). The same arguments apply under our moment assumption \eqref{eq:assumptions},
because they only require that \(Y_\beta(n,x)\) are positive i.i.d. random variables with mean one,
the walk has bounded increments, and \(F(\beta)\) exists and is finite.
\end{proof}

\begin{remark}[Weak disorder at criticality]\label{rem:critical-weak-disorder}
As in the deduction of \cite[Theorem~2.1]{JunkLacoin26}, Proposition~\ref{prop:supercritical-gap}
implies weak disorder at \(\beta_c\) whenever \(\lambda(\beta_c)<\infty\).
Indeed, since \(f(\beta)=\lambda(\beta)\) for \(0<\beta<\beta_c\),
convexity of \(f\) and left continuity of \(\lambda\) give
\[
 \lambda(\beta_c)=\lim_{\beta\uparrow\beta_c}f(\beta)
 \leq f(\beta_c)\leq\lambda(\beta_c).
\]
Thus \(F(\beta_c)=0\), which excludes strong disorder at $\beta_c$ by Proposition~\ref{prop:supercritical-gap}.
\end{remark}
\medskip

\begin{proof}[Proof of Lemma~\ref{lem:phase-maxima}]
We first outline some key proof steps. To bound \(\E[M_N^\omega]\), we perform a martingale decomposition of the
normalized point-to-plane partition function \(W_N^\omega:=\sum_x W_N^\omega(x)\)
by revealing the disorder variables \(\omega(n,x)\) one at a time.
Writing \(V_N^\omega\) for the quadratic variation of this martingale (see \eqref{eq:VNomega} below, and note that it is not
the predictable quadratic variation), a maximal inequality then gives
\begin{equation}\label{eq:phase-maximal-inequality}
 \E[M_N^\omega]\leq C\bigl(1+\E[\sqrt{V_N^\omega}]\bigr).
\end{equation}
The advantage of \eqref{eq:phase-maximal-inequality} is that \(\E[\sqrt{V_N^\omega}]\)
remains finite even when \(\sigma^2=\infty\), in which case the predictable quadratic variation is infinite.

The key is to control \(V_N^\omega\) using the quadratic form
\(\mathcal G_n^\omega\) defined in \eqref{eq:phase-green-potential} below.
Its kernel \(G_{n_0}\) is the Green kernel of the difference of two
independent walks, truncated at time \(n_0\). Junk and Lacoin~\cite[Section~5.3]{JunkLacoin26} use the
normalized version \(\mathcal G_n^\omega/(W_n^\omega)^2\), corresponding to
polymer endpoint probabilities. For \(\sigma^2<\infty\), the conditional drift calculation
\eqref{eq:phase-finite-variance-drift} then yields
\begin{equation}\label{eq:phase-drift-comparison}
 \E[\mathcal G_n^\omega-\mathcal G_{n-1}^\omega\mid\mathcal F_{n-1}]
 \geq \frac{\sigma^2 G_{n_0}(0,0)-1}{\sigma^2}\,
       \E[V_n^\omega-V_{n-1}^\omega\mid\mathcal F_{n-1}],
\end{equation}
where \(\mathcal F_{n-1}\) is generated by the disorder
through time \(n-1\). The difference \(\sigma^2 G_{n_0}(0,0)-1\) compares the positive drift
induced by the disorder and the negative drift induced by random walk averaging. 
We will actually prove a stronger version of \eqref{eq:phase-drift-comparison}  
by controlling the fluctuation that was averaged out in the conditional expectation
(see \eqref{eq:phase-truncated-square'}).
For \(\sigma^2 G_{n_0}(0,0)>1\), this leads to the bound
\begin{equation}\label{eq:phase-square-root-bound}
 \E[\sqrt{V_N^\omega}]
 \leq C\E[\sqrt{\mathcal G_N^\omega}]+C\E[M_N^{\mathrm{pt},\omega}].
\end{equation}
Substituting this into \eqref{eq:phase-maximal-inequality} together with the bound
\(\mathcal G_N^\omega\leq C M_N^\omega M_N^{\mathrm{pt},\omega}\) then gives
\begin{equation}\label{eq:phase-maxima-absorption}
 \E[M_N^\omega]
 \leq C\E\!\left[\sqrt{M_N^\omega M_N^{\mathrm{pt},\omega}}\right]
       +C\E[M_N^{\mathrm{pt},\omega}]
\leq\tfrac12\E[M_N^\omega]+C'\E[M_N^{\mathrm{pt},\omega}],
\end{equation}
using \(C\sqrt{ab}\leq a/2+C^2b/2\) for \(a,b\geq0\). Rearranging terms then gives \eqref{eq:phase-maxima}. 
\medskip

\emph{Step 1: Martingale decomposition.}
We prove \eqref{eq:phase-maximal-inequality} by revealing the disorder variables
one at a time and applying a martingale maximal inequality.
Let \(D\) be the simple random walk transition operator with
\((Df)(x):=(2d)^{-1}\sum_{|y-x|_1=1}f(y)\). Let
\(\xi(n,x):=Y_\beta(n,x)-1=e^{\beta\omega(n,x)-\lambda(\beta)}-1\),
and write \(\xi\) for a random variable with this common distribution.
Let us order the space-time sites $(n, x)$ reachable by the simple random
walk in increasing order of time, and at each time $n$, list the reachable
sites in a deterministic order \(x_{n,1},\ldots,x_{n,m_n}\). Let \(\mathcal F_{n,i}\) 
be the filtration generated by $\xi(n, x)$ with respect to this order. 
For \(0\leq i\leq m_n\),
let \(W_n^{\omega,(i)}(x)\) be the point-to-point partition function with the
factors \(Y_\beta(n,\cdot)\) included at the first \(i\) sites and replaced
by \(1\) at the remaining sites. Then \(W_n^{\omega,(m_n)}(x)=W_n^\omega(x)\), and
\begin{equation}\label{eq:phase-recursion}
 W_n^{\omega,(0)}(x)=(DW_{n-1}^\omega(\cdot))(x),\qquad
 W_n^\omega(x)=W_n^{\omega,(0)}(x)Y_\beta(n,x).
\end{equation}
Note that \(\sum_xW_n^{\omega,(0)}(x)=W_{n-1}^\omega\), and
the sequence \((\sum_xW_n^{\omega,(i)}(x))_{n,i}\) is a martingale with respect to
the filtration \((\mathcal F_{n,i})\), with initial value $1$ and increments
\[
 \Delta_{n,i}^\omega
 :=W_n^{\omega,(0)}(x_{n,i})\xi(n,x_{n,i}),\qquad 1\leq i\leq m_n.
\]
Define the running maximum of this martingale by 
\[
 \widehat M_N^\omega
 :=\max_{\substack{1\leq n\leq N\\0\leq i\leq m_n}}
       \sum_xW_n^{\omega,(i)}(x).
\]
Note that
\begin{equation}\label{eq:phase-partial-bounds}
 M_N^\omega\leq\widehat M_N^\omega\leq2M_N^\omega,
 \qquad \max_xW_n^{\omega,(i)}(x)\leq M_N^{\mathrm{pt},\omega},
\end{equation}
where the upper bound on \(\widehat M_N^\omega\) follows from
\(\sum_xW_n^{\omega,(i)}(x)\leq W_{n-1}^\omega+W_n^\omega\).
The quadratic variation of the martingale equals
\begin{equation}\label{eq:VNomega}
 V_N^\omega:=\sum_{n=1}^N\sum_{i=1}^{m_n}(\Delta_{n,i}^\omega)^2.
\end{equation}
Applying the discrete Burkholder--Davis--Gundy inequality with exponent one
\cite[Theorem~1.1]{BeiglbockSiorpaes15} to this martingale gives
\begin{equation}
 \E[M_N^\omega]\leq\E[\widehat M_N^\omega]
 \leq C\E[\sqrt{1+V_N^\omega}]
 \leq C\bigl(1+\E[\sqrt{V_N^\omega}]\bigr),
\end{equation}
which proves \eqref{eq:phase-maximal-inequality}.

\emph{Step 2: Bounding \(V_N^\omega\) in terms of a quadratic form \(\mathcal G_n^\omega\).}
For \(n_0\geq1\) to be chosen below, the truncated Green kernel in \eqref{eq:phase-green-kernel} acts on \(f\) by
\[
 (G_{n_0}f)(x):=\sum_y G_{n_0}(x,y)f(y)=\sum_{j=1}^{n_0}(D^{2j}f)(x).
\]
Note that \(G_{n_0}(0,0)\uparrow G_\infty(0,0)\) as \(n_0\to\infty\). Similar to \cite[Section~5.3]{JunkLacoin26},
we define the following quadratic form in the polymer point-to-point partition functions
\begin{equation}\label{eq:phase-green-potential}
 \begin{aligned}
 \mathcal G_n^\omega
 :=\langle W_n^\omega(\cdot),G_{n_0}W_n^\omega(\cdot)\rangle
 :=\sum_{x,y}W_n^\omega(x)G_{n_0}(x,y)W_n^\omega(y)
 =\sum_{j=1}^{n_0}\|D^jW_n^\omega(\cdot)\|_2^2,
 \end{aligned}
\end{equation}
where \(\langle f,g\rangle:=\sum_{x\in\Z^d}f(x)g(x)\) and \(\|\cdot\|_2\)
denote the inner product and norm on \(\ell^2(\Z^d)\). Using $\sup_y W_n^\omega(y) \leq M_N^{\mathrm{pt},\omega}$, we obtain
\begin{equation}\label{eq:phase-potential-bound}
 0\leq \mathcal G_N^\omega
 \leq n_0 M_N^{\mathrm{pt},\omega} M_N^\omega \leq n_0 M_N^{\mathrm{pt},\omega}\widehat M_N^\omega,
\end{equation}
which was used in \eqref{eq:phase-maxima-absorption}.

We next compare the increments of \(\mathcal G_n^\omega\) and
\(V_n^\omega\). We first rewrite 
\begin{equation}\label{eq:phase-increment-decomposition}
 \begin{aligned}
 \mathcal G_n^\omega-\mathcal G_{n-1}^\omega
 &=\bigl[\mathcal G_n^\omega
          -\langle W_n^{\omega,(0)}(\cdot),G_{n_0}W_n^{\omega,(0)}(\cdot)\rangle\bigr]\\
 &\quad+\bigl[\langle W_n^{\omega,(0)}(\cdot),G_{n_0}W_n^{\omega,(0)}(\cdot)\rangle
          -\mathcal G_{n-1}^\omega\bigr],
 \end{aligned}
\end{equation}
where we recall from \eqref{eq:phase-recursion} that
\(W_n^{\omega,(0)}(\cdot)=DW_{n-1}^\omega(\cdot)\). Note that the first term in 
\eqref{eq:phase-increment-decomposition} computes the change created by revealing
the disorder variables at time \(n\), while the second term computes the change created
by applying $D$ to $W_{n-1}^\omega(\cdot)$, which shifts the sum in
\eqref{eq:phase-green-potential} and leads to the following cancellations:
\begin{equation}\label{eq:phase-averaging}
 \begin{aligned}
 \langle W_n^{\omega,(0)}(\cdot),G_{n_0}W_n^{\omega,(0)}(\cdot)\rangle-\mathcal G_{n-1}^\omega
 &=\sum_{j=1}^{n_0}
   \bigl(\|D^{j+1}W_{n-1}^\omega(\cdot)\|_2^2-\|D^jW_{n-1}^\omega(\cdot)\|_2^2\bigr)\\
 &=-\|W_n^{\omega,(0)}(\cdot)\|_2^2+\|D^{n_0+1}W_{n-1}^\omega(\cdot)\|_2^2 \\
 & \geq-\|W_n^{\omega,(0)}(\cdot)\|_2^2.
 \end{aligned}
\end{equation}
For the first term in \eqref{eq:phase-increment-decomposition}, revealing the disorder at one additional
site \(x:=x_{n,i}\) changes the partition function by
\[
 W_n^{\omega,(i)}(y)-W_n^{\omega,(i-1)}(y)
 =W_n^{\omega,(0)}(x)\xi(n,x)\1_{\{y=x\}}
 =\Delta_{n,i}^\omega\1_{\{y=x\}}.
\]
Expanding the quadratic form using this increment gives
\begin{equation}\label{eq:phase-one-site-increment}
\langle W_n^{\omega,(i)}(\cdot),G_{n_0}W_n^{\omega,(i)}(\cdot)\rangle
  -\langle W_n^{\omega,(i-1)}(\cdot),G_{n_0}W_n^{\omega,(i-1)}(\cdot)\rangle
 = 2C_{n,i}^\omega\xi(n,x)+G_{n_0}(0,0)(\Delta_{n,i}^\omega)^2,
\end{equation}
where
\begin{equation}\label{eq:phase-coefficient-definition}
 C_{n,i}^\omega:=W_n^{\omega,(0)}(x)(G_{n_0}W_n^{\omega,(i-1)}(\cdot))(x)\geq0.
\end{equation}
Since \(G_{n_0}\) is deterministic and \(W_n^{\omega,(i-1)}(y)\) is
\(\mathcal F_{n,i-1}\)-measurable for every \(y\), \(C_{n,i}^\omega\) is
\(\mathcal F_{n,i-1}\)-measurable and hence independent of \(\xi(n,x)\).
Summing
\eqref{eq:phase-averaging} and \eqref{eq:phase-one-site-increment} gives
\begin{equation}\label{eq:phase-untruncated-bound}
 \mathcal G_N^\omega-\mathcal G_0^\omega
 \geq G_{n_0}(0,0)V_N^\omega-A_N^\omega
      +2\sum_{n,i}C_{n,i}^\omega\xi(n,x_{n,i}), \quad \mbox{with } A_N^\omega:=\sum_{n=1}^N\|W_n^{\omega,(0)}(\cdot)\|_2^2.
\end{equation}
To bound \(V_N^\omega\), it remains to compare
\(A_N^\omega\) with \(V_N^\omega\) and control the last sum.

To get some intuition for the terms in \eqref{eq:phase-untruncated-bound}, suppose \(\sigma^2=\E[\xi^2]<\infty\), and take
conditional expectations of the increments as follows. Independence between $\xi(n, x_{n, i})$ and the earlier disorder 
variables gives 
\[
 \E\!\left[(\Delta_{n,i}^\omega)^2\mid\mathcal F_{n,i-1}\right]
 =\sigma^2\,W_n^{\omega,(0)}(x_{n,i})^2.
\]
Summing over \(i\) and conditioning on \(\mathcal F_{n-1}\) gives
\begin{equation}
 \E[V_n^\omega-V_{n-1}^\omega\mid\mathcal F_{n-1}]
 =\sigma^2\|W_n^{\omega,(0)}(\cdot)\|_2^2,
\end{equation}
where \(\mathcal F_{n-1}\) is generated by the disorder through time \(n-1\).
Taking conditional expectations in \eqref{eq:phase-one-site-increment} and 
using \eqref{eq:phase-averaging} gives
\begin{equation}\label{eq:phase-finite-variance-drift}
 \E[\mathcal G_n^\omega-\mathcal G_{n-1}^\omega\mid\mathcal F_{n-1}]
 =(\sigma^2 G_{n_0}(0,0)-1)\|W_n^{\omega,(0)}(\cdot)\|_2^2
   +\|D^{n_0+1}W_{n-1}^\omega(\cdot)\|_2^2.
\end{equation}
These identities give \eqref{eq:phase-drift-comparison} and explain the
condition \(\sigma^2 G_{n_0}(0,0)>1\): on average, the gain from disorder in
the first term in \eqref{eq:phase-increment-decomposition} exceeds the
loss from the second term. In what follows, we will control the fluctuations
hidden in this conditional expectation calculation and also allow \(\sigma^2=\infty\).

We first compare \(A_N^\omega\) with \(V_N^\omega\) using the bounded
factors \(\xi^2\1_{\{|\xi|\leq K\}}\). This truncation ensures that the truncated
factor has finite variance even when \(\sigma^2=\infty\). Since
\(G_{n_0}(0,0)\uparrow G_\infty(0,0)\) and \(\sigma^2 G_\infty(0,0)>1\),
we can fix finite \(n_0,K\) such that
\[
 \sigma_K^2:=\E[\xi^2\1_{\{|\xi|\leq K\}}]\quad \mbox{and} \quad G_{n_0}(0,0)\sigma_K^2>1.
\]
We define the truncated and
conditionally centered version of \(V_N^\omega\) by
\[
 \overline V_{N,K}^\omega:=\sum_{n,i}W_n^{\omega,(0)}(x_{n,i})^2
       (\xi(n,x_{n,i})^2\1_{\{ |\xi(n,x_{n,i})|\leq K\}}-\sigma_K^2).
\]
For every realization of the disorder,
\begin{equation}\label{eq:phase-truncated-square}
 \begin{aligned}
 V_N^\omega
 =\sum_{n,i}W_n^{\omega,(0)}(x_{n,i})^2\xi(n,x_{n,i})^2
 &\geq\sum_{n,i}W_n^{\omega,(0)}(x_{n,i})^2\xi(n,x_{n,i})^2
           \1_{\{|\xi(n,x_{n,i})|\leq K\}}\\
 &=\overline V_{N,K}^\omega +\sigma_K^2A_N^\omega,
 \end{aligned}
\end{equation}
where the last equality uses
\(\sum_{n,i}W_n^{\omega,(0)}(x_{n,i})^2=A_N^\omega\).
The inequality \(G_{n_0}(0,0)\sigma_K^2>1\) allows us to absorb the term
\(-A_N^\omega\) in \eqref{eq:phase-untruncated-bound}, while retaining
the fluctuation \(\overline V_{N,K}^\omega\).

We next control the term $\sum_{n,i}C_{n,i}^\omega\xi(n,x_{n,i})$ in 
\eqref{eq:phase-untruncated-bound}.
Choose \(\varepsilon>0\) with \((G_{n_0}(0,0)-\varepsilon)\sigma_K^2>1+\varepsilon\).
We truncate \(\xi\) to ensure finite conditional variance, which will be needed in
\eqref{eq:phase-brackets}. For \(H>1\), allowing
\(H=\infty\) when \(\sigma^2<\infty\), define
\[
 r_H:=\E[\xi\1_{\{\xi>H\}}],\qquad
 \xi_H:=\xi_H(n, x):= \xi(n, x)\1_{\{\xi(n, x)\leq H\}}+r_H.
\]
Note that since \(\xi\geq-1\) and \(\E[\xi]=0\), \(r_H\downarrow0\) as $H\uparrow\infty$. 
Positivity of \(C_{n,i}^\omega\) gives
\begin{equation}\label{eq:phase-linear-truncation}
C_{n,i}^\omega\xi(n,x)
\geq C_{n,i}^\omega\xi_H(n,x)- r_HC_{n,i}^\omega.
\end{equation}
Define
\begin{equation}\label{eq:LNH}
 L_{N,H}^\omega:=2\sum_{n,i}C_{n,i}^\omega\xi_H(n,x_{n,i}).
\end{equation}
In the sums defining \(L_{N,H}^\omega\) and \(\overline V_{N,K}^\omega\), the coefficients
\(2C_{n,i}^\omega\) and \(W_n^{\omega,(0)}(x_{n,i})^2\) are
\(\mathcal F_{n,i-1}\)-measurable but need not be integrable when \(\sigma^2=\infty\).
Since they multiply centered, square-integrable functions of \(\xi(n,x_{n,i})\),
the partial sums are local martingales with respect to \((\mathcal F_{n,i})\)
(see the stopping argument after \eqref{eq:phase-lenglart}).
To bound the truncation error \(r_H\sum_{n,i}C_{n,i}^\omega\) in
\eqref{eq:phase-linear-truncation}, recall the definition of \(C_{n,i}^\omega\) in 
\eqref{eq:phase-coefficient-definition} and use the fact
that \(W_n^{\omega,(i-1)}(y)\leq W_n^{\omega,(0)}(y)+W_n^\omega(y)\)
to bound
\begin{equation}\label{eq:phase-linear-coefficient-bound}
 \begin{aligned}
 \sum_i C_{n,i}^\omega & = \sum_i W_n^{\omega,(0)}(x_{n, i})(G_{n_0}W_n^{\omega,(i-1)}(\cdot))(x_{n, i}) \\
 &\leq\langle W_n^{\omega,(0)}(\cdot),G_{n_0}W_n^{\omega,(0)}(\cdot)\rangle
       +\langle W_n^{\omega,(0)}(\cdot),G_{n_0}W_n^\omega(\cdot)\rangle\\
 &\leq n_0\bigl(\|W_n^{\omega,(0)}(\cdot)\|_2^2+
                  \|W_n^{\omega,(0)}(\cdot)\|_2\|W_n^\omega(\cdot)\|_2\bigr) \\
 &\leq \frac{n_0}{2}\bigl(3\|W_n^{\omega,(0)}(\cdot)\|_2^2+ \|W_n^\omega(\cdot)\|_2^2\bigr),
 \end{aligned}
\end{equation}
where the second last inequality follows from Cauchy--Schwarz and the \(\ell^2\) contraction
of \(D^{2j}\), since \(G_{n_0}=\sum_{j=1}^{n_0}D^{2j}\).
By \eqref{eq:phase-recursion} and the definition of \(\Delta_{n,i}^\omega\),
\begin{equation}\label{eq:phase-restored-l2-bound}
 \begin{aligned}
 \|W_n^\omega(\cdot)\|_2^2
 =\sum_i\bigl(W_n^{\omega,(0)}(x_{n,i})+\Delta_{n,i}^\omega\bigr)^2
 \leq2\|W_n^{\omega,(0)}(\cdot)\|_2^2+2\sum_i(\Delta_{n,i}^\omega)^2.
 \end{aligned}
\end{equation}
Substituting this bound into \eqref{eq:phase-linear-coefficient-bound} and summing over \(n\) 
then gives 
\begin{equation}\label{eq:phase-coefficient-sum}
 \begin{aligned}
2 r_H  \sum_{n,i}C_{n,i}^\omega
  \leq  2 r_H\, n_0 \left(\tfrac52 A_N^\omega+V_N^\omega\right) \leq \varepsilon(A_N^\omega+V_N^\omega),
 \end{aligned}
\end{equation}
where the last bound holds for any $\varepsilon>0$ by choosing $H$ large enough. Then \eqref{eq:phase-linear-truncation}
gives
\[
 2\sum_{n,i}C_{n,i}^\omega\xi(n,x_{n,i})
 \geq L_{N,H}^\omega-\varepsilon(A_N^\omega+V_N^\omega).
\]
Substituting into \eqref{eq:phase-untruncated-bound} gives
\begin{equation}\label{eq:phase-drift}
 \mathcal G_N^\omega\geq \mathcal G_0^\omega+(G_{n_0}(0,0)-\varepsilon)V_N^\omega
                         -(1+\varepsilon)A_N^\omega+L_{N,H}^\omega.
\end{equation}
We apply the bound \eqref{eq:phase-truncated-square} to \(\alpha V_N^\omega\) to absorb 
 \(-(1+\varepsilon)A_N^\omega\), with $\alpha$ chosen to satisfy
  \((1+\varepsilon)/\sigma_K^2<\alpha<G_{n_0}(0,0)-\varepsilon\). This gives
\[
 \mathcal G_N^\omega\geq\mathcal G_0^\omega
 +(G_{n_0}(0,0)-\varepsilon-\alpha)V_N^\omega
 +(\alpha \sigma_K^2-1-\varepsilon)A_N^\omega+L_{N,H}^\omega+\alpha \overline V_{N,K}^\omega.
\]
Since \(\mathcal G_0^\omega\geq0\), setting
\(c:=\min\{G_{n_0}(0,0)-\varepsilon-\alpha,\alpha \sigma_K^2-1-\varepsilon\}>0\) yields
\begin{equation}\label{eq:phase-truncated-square'}
 c(V_N^\omega+A_N^\omega)
 \leq\mathcal G_N^\omega+|L_{N,H}^\omega+\alpha \overline V_{N,K}^\omega|.
\end{equation}
Taking square root and expectation on both sides and using $\sqrt{a+b}\leq \sqrt{a}+\sqrt{b}$ then gives
\begin{equation}\label{eq:phase-root-reduction}
 \sqrt c\,\E[\sqrt{V_N^\omega+A_N^\omega}]
 \leq\E[\sqrt{\mathcal G_N^\omega}]
     +\E[\sqrt{|L_{N,H}^\omega|}]
     +\sqrt\alpha\,\E[\sqrt{|\overline V_{N,K}^\omega|}].
\end{equation}

\emph{Step 3: Bounds on the martingale errors and proof of \eqref{eq:phase-square-root-bound}.} We will prove that, for every \(t>0\),
\begin{equation}\label{eq:phase-error-bound}
 \E[\sqrt{|L_{N,H}^\omega|}]+\E[\sqrt{|\overline V_{N,K}^\omega|}]
 \leq C\E[(M_N^{\mathrm{pt},\omega})^{1/2}(A_N^\omega)^{1/4}]
 \leq t\E[\sqrt{A_N^\omega}]+C_t\E[M_N^{\mathrm{pt},\omega}],
\end{equation}
where the second inequality uses $2ab \leq ta^2+b^2/t$.
Applying \eqref{eq:phase-error-bound} in \eqref{eq:phase-root-reduction} and choosing
\(t>0\) sufficiently small gives
\begin{equation}\label{eq:phase-square-root-absorption}
 \begin{aligned}
 \sqrt c\,\E[\sqrt{V_N^\omega+A_N^\omega}]
 &\leq\E[\sqrt{\mathcal G_N^\omega}]
      +(1+\sqrt\alpha)\bigl(t\E[\sqrt{A_N^\omega}]+C_t\E[M_N^{\mathrm{pt},\omega}]\bigr)\\
 &\leq\E[\sqrt{\mathcal G_N^\omega}]
      +\frac{\sqrt c}{2}\E[\sqrt{V_N^\omega+A_N^\omega}]
      +C\E[M_N^{\mathrm{pt},\omega}].
 \end{aligned}
\end{equation}
Rearranging terms then gives \eqref{eq:phase-square-root-bound}, and \eqref{eq:phase-maxima}.

It remains to prove \eqref{eq:phase-error-bound}.
For a square-integrable martingale \((X_j,\mathcal F_j)_{j=0}^m\) started at zero,
its predictable quadratic variation is defined by
\begin{equation}\label{eq:phase-predictable-variation}
 \langle X\rangle_j
 :=\sum_{i=1}^j\operatorname{Var}(X_i-X_{i-1}\mid\mathcal F_{i-1})
 =\sum_{i=1}^j\E[(X_i-X_{i-1})^2\mid\mathcal F_{i-1}].
\end{equation}
Lenglart's domination inequality~\cite[Section~1, Corollary~II]{Lenglart77},
applied to \(X^2\) and \(\langle X\rangle\) with exponent \(1/4\), gives
\begin{equation}\label{eq:phase-lenglart}
 \E\!\left[\max_{j\leq m}|X_j|^{1/2}\right]
 \leq C\E[\langle X\rangle_m^{1/4}].
\end{equation}
We can apply this bound to the local martingales \(L_{\cdot,H}^\omega\) and \(\overline V_{\cdot,K}^\omega\)
stopped before the first increment for which either \(C_{n,i}^\omega\) or \(W_n^{\omega,(0)}(x_{n,i})^2\) exceeds a fixed threshold.
These stopped processes are square-integrable martingales, and hence \eqref{eq:phase-lenglart}
applies. Letting the threshold tend to infinity and applying Fatou's lemma then gives
\begin{equation*}
 \E[\sqrt{|L_{N,H}^\omega|}]+\E[\sqrt{|\overline V_{N,K}^\omega|}]
 \leq C\E\!\left[\langle L_{\cdot,H}^\omega\rangle_N^{1/4}
                         +\langle\overline V_{\cdot,K}^\omega\rangle_N^{1/4}\right]
\leq C\E\!\left[\big(\langle L_{\cdot,H}^\omega\rangle_N
                         +\langle\overline V_{\cdot,K}^\omega\rangle_N\big)^{1/4}\right].
\end{equation*}
The bound in \eqref{eq:phase-error-bound} follows once we show
\begin{equation}\label{eq:phase-brackets}
 \langle L_{\cdot,H}^\omega\rangle_N+\langle \overline V_{\cdot,K}^\omega\rangle_N
 \leq C(M_N^{\mathrm{pt},\omega})^2A_N^\omega.
\end{equation}
We first bound \(\langle L_{\cdot,H}^\omega\rangle_N\). By its definition in \eqref{eq:LNH}, 
\begin{equation}
 \langle L_{\cdot,H}^\omega\rangle_N
 =4\E[\xi_H^2]\sum_{n,i}(C_{n,i}^\omega)^2
 \leq C(M_N^{\mathrm{pt},\omega})^2A_N^\omega,
\end{equation}
where we used \(C_{n,i}^\omega\leq n_0M_N^{\mathrm{pt},\omega}W_n^{\omega,(0)}(x_{n,i})\)
by \eqref{eq:phase-coefficient-definition}, and $A_N^\omega=\sum_{n=1}^N\|W_n^{\omega,(0)}(\cdot)\|_2^2$.

Similarly,
\begin{equation}
 \langle\overline V_{\cdot,K}^\omega\rangle_N
 =\operatorname{Var}(\xi^2\1_{\{|\xi|\leq K\}})
    \sum_{n,i}W_n^{\omega,(0)}(x_{n,i})^4
 \leq C(M_N^{\mathrm{pt},\omega})^2A_N^\omega.
\end{equation}
This proves \eqref{eq:phase-brackets} and concludes the proof of Lemma~\ref{lem:phase-maxima}.
\end{proof}

\section*{Acknowledgements}
We thank Stefan Junk for pointing out that, for bounded disorder, the
derivative bound \eqref{eq:junk-derivative} in Remark~\ref{rem:junk-temperature}
follows from his earlier results~\cite{Junk20, Junk23}. We also thank
Francesco Caravenna for helpful comments on the first draft.
R.~Sun is supported by NUS grant A-8004725-00-00.
R.~Wei is supported by NSFC grant No.~12401170.

\section*{Statement on AI use}
We used OpenAI's GPT 6, 6.1, 6.2 and 6.3 extensively in this project. Theorem \ref{thm:main} under the assumption
$F(\beta)<0$ was first proved using GPT 6 in September~2026. In the process of digesting the arguments,
we obtained simplifications and further extensions. The central part of our contribution is to distill the 
key ideas and present them as clearly as we can, which is accomplished through a long
iterative process of mathematical discussions and revisions with AI assistance. The authors are responsible for the
final manuscript. 

GPT 6.3 was also used to prepare the Lean formalization of our results~\cite{FullPathOverlap100},
which uses the Lean library \emph{Directed Polymer, SHF and KPZ}~\cite{DirectedPolymer010}.

\raggedbottom

\end{document}